\documentclass[11pt]{article}
\usepackage[margin=1.05in]{geometry}
\usepackage[T1]{fontenc}
\usepackage{lmodern}
\usepackage{microtype}
\usepackage{amsmath,amssymb,amsthm,mathtools,booktabs,graphicx,longtable,pdflscape}
\DeclareGraphicsExtensions{.pdf,.png,.jpg}
\usepackage{algorithm,algpseudocode}
\algrenewcommand\algorithmicrequire{\textbf{Input:}}
\usepackage[colorlinks=true,linkcolor=blue,citecolor=blue,urlcolor=blue]{hyperref}

\newtheorem{theorem}{Theorem}[section]
\newtheorem{proposition}[theorem]{Proposition}
\newtheorem{lemma}[theorem]{Lemma}
\newtheorem{corollary}[theorem]{Corollary}
\theoremstyle{remark}
\newcommand{\R}{\mathbb R}
\newcommand{\prox}{\operatorname{prox}}
\newcommand{\dist}{\operatorname{dist}}
\newcommand{\diag}{\operatorname{diag}}
\newcommand{\Z}{\mathcal Z^\star}
\newcommand{\Lagr}{\mathcal L}

\newcommand{\norm}[2]{\left\|#1\right\|_{#2}}
\newcommand{\ip}[2]{\left\langle #1,#2\right\rangle}

\title{PAPC-LP: A predictor--corrector method for large-scale linear programming}
\author{
  Sergei Kudria\\
  {\small CUHKSZ}\\
  {\small\texttt{sergeikudria@link.cuhk.edu.cn}}
  \and
  Jason Luo\\
  {\small MIT}\\
  {\small\texttt{luojason@mit.edu}}
  \and
  Xiaodong Luo\\
  {\small SRIBD}\\
  {\small\texttt{xiaodongluo@cuhk.edu.cn}}}  
\date{} 
\begin{document}
\emergencystretch=2em
\maketitle

\begin{abstract}
We develop a first-order method for large-scale linear programming based on a proximal predictor--corrector iteration. Our rule for choosing the relaxation parameter at each iteration allows values close to two without a line search, even when the proximal mapping of the primal objective is nonaffine. With fixed step sizes, we prove that the iterates converge and that the primal--dual gap of a weighted average is $O(1/k)$ over any bounded set of primal and dual variables. For LP, the distance from the iterates to the solution set converges linearly to zero, while the distance from the weighted average is at most $O(1/k)$ times the initial distance for starting points in a fixed bounded set. A scalar example shows how oscillations can cancel in the average even when over-relaxation slows convergence of the last iterate. When no saddle point exists, we use the iterates to construct an approximate certificate of primal or dual infeasibility whose distance to the set of certificates of that type is $O(1/k)$ after normalization. At restarts, we adjust the step sizes separately for each coordinate. The solver uses two sparse matrix--vector multiplications per inner iteration. We compare PAPC-LP with HPR-LP on 59 benchmark linear programs with a stopping tolerance of $10^{-8}$ and a time limit of 1000 seconds. Under their respective stopping criteria, PAPC-LP solves 43 instances and the CPU implementation of HPR-LP solves 31. On the 31 instances solved by both methods, the geometric mean of the ratios of HPR-LP time to PAPC-LP time is 2.73.
\end{abstract}

\noindent\textbf{Keywords:} linear programming; primal--dual splitting; over-relaxation; preconditioning.

\section{Introduction}
The simplex method and interior-point methods are the standard approaches to linear programming (LP). On large sparse LPs, the cost and memory requirements of sparse matrix factorizations can become prohibitive. First-order methods offer an alternative in which sparse matrix--vector multiplications account for most of the computational cost. Recent solvers include PDLP \cite{pdlp21,pdlp25}, based on the primal--dual hybrid gradient (PDHG) method, and HPR-LP \cite{hpr}, based on Halpern Peaceman--Rachford splitting.

We study a proximal predictor--corrector iteration motivated by the proximal alternating predictor--corrector (PAPC) method of Drori et al.\ \cite{papc}. To handle bounds on the variables, we use proximal mappings in all three steps, as in the primal--dual fixed-point (PDFP) method of Chen et al.\ \cite{pdfp}. The primal predictor uses the current dual variable. We then update the dual variable using the predictor and repeat the primal step with the updated dual variable to obtain the corrector. Our objective is to accelerate this iteration for LP without increasing the number of sparse matrix--vector multiplications per iteration. When the variables have lower and upper bounds, the predictor and corrector may lie on different faces of the box. Convergence results that require the proximal mapping of the primal objective to be affine then no longer apply. We multiply the step by a relaxation parameter $r$. We use the difference between the predictor and corrector to determine how large $r$ can be.

Our contributions are as follows.
\begin{enumerate}
\item We derive an inequality that describes how the squared distance from the iterate to an arbitrary point changes at each iteration. Applying it to a saddle point shows how to choose the relaxation parameter $r$ without additional matrix--vector multiplications. The parameter can be close to two even when the proximal mappings are nonaffine. For each fixed relaxation parameter in $(\sqrt{2},2)$, we give a scalar LP in which the iterates cycle. Without the variable bounds, the same step sizes guarantee convergence because their product is less than one. For LP, this inequality and a polyhedral error bound imply linear convergence of the distance to the saddle-point set.
\item By summing the inequality over the iterations, we obtain an $O(1/k)$ bound on the primal--dual gap of a weighted average over any bounded set of primal and dual variables. At iteration $k$, we weight the primal predictor and the dual iterate before relaxation by the relaxation parameter $r_k$. For LP, the distance from the average to the set of saddle points is at most $O(1/k)$ times the initial distance to that set. On a scalar LP, we show that over-relaxation can improve the accuracy of the average while slowing convergence of the last iterate.
\item At restarts, we adjust the step sizes for individual primal and dual coordinates using a weighted diagonal preconditioner. For any choice of positive weights, the step sizes satisfy the inequality required for convergence~\eqref{eq:metric}. After the initial restarts, we compare the residual at the proposed restart point with the largest residual at recent restart points. We measure all these residuals in a fixed metric so they remain comparable as the step sizes change. Under uniform upper and positive lower bounds on the eigenvalues of the metric matrices, the resulting acceptance criterion guarantees convergence even if we accept infinitely many restarts.
\end{enumerate}

We implement the resulting method, PAPC-LP, and compare it with HPR-LP on 59 benchmark LPs (Section~\ref{sec:exp}). In Section~\ref{sec:certificates}, we establish that, in the absence of a saddle point, we can extract an approximate certificate of primal or dual infeasibility from the iterates. After normalization, its distance to the corresponding set of certificates is $O(1/N)$.

\subsection{Related work}\label{sec:related}
\paragraph{Predictor--corrector methods.}
Loris and Verhoeven \cite{loris}, Chen et al.\ \cite{pdfp2o}, and Drori et al.\ \cite{papc} develop primal--dual splitting methods for the sum of a smooth convex function and a nonsmooth function composed with a linear mapping. PDFP \cite{pdfp} includes an additional proximable function of the primal variable. Setting the smooth term to zero in PDFP gives the iteration studied here.

When the proximal mapping of the primal objective is affine, expressing the PDFP iteration as a preconditioned splitting method permits a wider range of values of $r$ \cite[Theorem~4.4]{condatsurvey}. For LPs with bounds on the variables, however, the proximal mapping is generally nonlinear. Zhu and Zhang \cite{zhupc} study prediction--correction variants, while Huang et al.\ \cite{huangrv} study relaxed variable-metric PDFP for a smooth primal objective plus a nonsmooth function composed with a linear map. Bai and Rao \cite{bairao} develop a generalized prediction--correction framework with a modified dual prediction and a matrix-based correction. Our choice of $r$ also applies when the proximal mapping of the primal objective is nonlinear. 

\paragraph{Acceleration and averaging.}
Accelerated predictor--corrector methods for smooth, strongly convex objectives with affine constraints were developed in \cite{kovalev,salim}. Condat et al.\ \cite{condat2026} extend acceleration to regimes in which smoothness and properties of the linear operator can provide curvature in the dual variables. The PDFP method of Zhu \cite[Theorem~4]{zhua2025} uses the smoothness of one objective term to accelerate convergence. Its gap estimate requires the composed function to be Lipschitz continuous. Recent accelerated three-operator schemes \cite{sadiev2026} also exploit additional smoothness or curvature. For LPs with bounds on the variables, we use the linear constraints and piecewise affine projections to bound the distance to the solution set without assuming strong convexity.

Averaging also offers a way to accelerate convergence without strong convexity. When $r$ is close to two, the iterates can oscillate, as in Peaceman--Rachford splitting. Ergodic convergence of Peaceman--Rachford splitting and its relation to Halpern iteration are studied in \cite{ergodicpr,hprrelationships}. The inequality we use to choose $r$ also bounds the primal--dual gap of our weighted average over bounded sets.

\paragraph{First-order LP solvers.}
PDLP combines PDHG with diagonal scaling, adaptive step sizes, primal--dual rebalancing and restarts \cite{pdlp21,pdlp25}. The effect of restarts has been analyzed through saddle-point sharpness \cite{sharpness}. The role of active sets and local conditioning in PDHG is studied in \cite{geometrypdhg}. HPR-LP \cite{hpr} uses Halpern iteration with adjustments to the penalty parameter and restarts. In PAPC-LP, we adapt the step sizes at each restart by adjusting the primal and dual weights independently in the diagonal preconditioner of Chambolle and Pock \cite{pc,chambollepock2016}. To compare restart points as the preconditioner changes, we measure the residual in a fixed metric.

\section{Formulation and notation}\label{sec:model}
\subsection{Notation}
We use $\R_+^n$ and $\R_{++}^n$ for the nonnegative and positive orthants. For a scalar $t$, $(t)_+=\max\{0,t\}$ and $(t)_-=\max\{0,-t\}$. These operations are applied componentwise to vectors. For $A\in\R^{m\times n}$, $A_{j,:}$ and $A_{:,i}$ denote its $j$th row and $i$th column. For index sets $I,J$, $x_I$ denotes the subvector of $x$ indexed by $I$, and $A_{J,I}$ denotes the submatrix of $A$ with rows indexed by $J$ and columns indexed by $I$. The identity matrix and all-ones vector are denoted by $I$ and $\mathbf 1$, respectively. The componentwise product is denoted by $\odot$. Let $\diag(d)$ denote the diagonal matrix with diagonal entries $d_i$.

We use $\|\cdot\|$ and $\|\cdot\|_2$ for both the Euclidean norm and its induced matrix norm. For a positive definite matrix $H$, $\|x\|_H=\sqrt{x^\top Hx}$ and $\dist_H(x,S)=\inf_{s\in S}\|x-s\|_H$. We omit the subscript for Euclidean distance.

For a nonempty closed convex set $S$, let $\Pi_S$ and $\delta_S$ denote its Euclidean projection and indicator function. Its recession cone and normal cone are
\begin{align*}
 \operatorname{rec}S&=\{d:x+td\in S\ \text{for all }x\in S,\ t\ge0\},\\
 N_S(x)&=\{s:s^\top(w-x)\le0\ \text{for all }w\in S\}\qquad(x\in S).
\end{align*}
For a proper closed convex function $h$, $h^*(s)=\sup_x(s^\top x-h(x))$ is its conjugate, and $\partial h$ denotes its subdifferential. The proximal mapping of $h$ in the metric induced by $H$ is
\[
 \prox_h^H(a)=\arg\min_x\left\{h(x)+\tfrac12\|x-a\|_H^2\right\}.
\]
In particular, $\delta_S^*$ is the support function of $S$. For a box $K=\prod_{i=1}^d K_i$ with coordinate intervals $K_i=[a_i,b_i]$, the projection onto $K$ is given by $[\Pi_K(x)]_i=\min\{b_i,\max\{a_i,x_i\}\}$.

Let $z=(x,y)$. Superscripts index the inner iterates. Let $v$ denote the primal predictor, $\hat x$ the primal corrector, $\hat z=(\hat x,\hat y)$ the unrelaxed iterate, and $\bar z=(\bar x,\bar y)$ the weighted average defined below. The vectors of positive step sizes are $\tau\in\R_{++}^n$ and $\eta\in\R_{++}^m$, with $T=\diag(\tau)$ and $E=\diag(\eta)$.

\subsection{Saddle-point formulation}
Consider the linear program
\begin{equation}\label{eq:lp}
 \min_{x\in X}\ c^\top x\qquad\text{subject to}\qquad Ax\in C,
\end{equation}
where $A\in\R^{m\times n}$, $c\in\R^n$ and
\[
 X=\prod_{i=1}^n[\ell_i,u_i],\qquad
 C=\prod_{j=1}^m[\underline b_j,\overline b_j]
\]
are nonempty boxes, possibly with infinite endpoints. Each constraint may have a lower bound, an upper bound, or both. The same holds for the variables.

Define
\begin{equation}\label{eq:saddle}
 f(x)=c^\top x+\delta_X(x),\qquad g(y)=\delta_C^*(y),\qquad
 \Lagr(x,y)=f(x)+y^\top Ax-g(y).
\end{equation}
The dual domain $Y=\operatorname{dom}g$ is a Cartesian product of intervals $Y_j$, where
\[
Y_j=\begin{cases}
 \mathbb R,&-\infty<\underline b_j\le\overline b_j<\infty,\\
 \mathbb R_+,&\underline b_j=-\infty,\ \overline b_j<\infty,\\
 \mathbb R_-,&\underline b_j>-\infty,\ \overline b_j=\infty,\\
 \{0\},&\underline b_j=-\infty,\ \overline b_j=\infty.
\end{cases}
\]
For $y\in Y$,
\[
 g(y)=\sum_{j:\overline b_j<\infty}\overline b_j(y_j)_+
 -\sum_{j:\underline b_j>-\infty}\underline b_j(-y_j)_+.
\]
For fixed $x$, the supremum of $y^\top Ax-g(y)$ over $y$ is zero if $Ax\in C$ and $+\infty$ otherwise. Thus \eqref{eq:lp} is equivalent to $\inf_x\sup_y\Lagr(x,y)$. The saddle points of $\Lagr$ satisfy
\begin{equation}\label{eq:kkt}
 0\in\partial f(x)+A^\top y,\qquad 0\in\partial g(y)-Ax.
\end{equation}
We denote the set of saddle points by $\Z$ and assume that $\Z\ne\varnothing$, except in Section~\ref{sec:certificates} and its supporting appendix. 

\section{The predictor--corrector method}\label{sec:relax}
\subsection{Iteration and relaxation}
Given $z=(x,y)$ and positive diagonal step-size matrices $T,E$, the predictor--corrector iteration computes
\begin{subequations}\label{eq:pc}
\begin{align}
 v&=\prox_f^{T^{-1}}(x-TA^\top y),\label{eq:predict}\\
 \hat y&=\prox_g^{E^{-1}}(y+EAv),\label{eq:dual}\\
 \hat x&=\prox_f^{T^{-1}}(x-TA^\top\hat y).\label{eq:correct}
\end{align}
\end{subequations}
For the LP formulation \eqref{eq:lp}, these updates become
\begin{align*}
 v&=\Pi_X\bigl(x-T(c+A^\top y)\bigr),\\
 \hat y&=y+EAv-E\Pi_C(E^{-1}y+Av),\\
 \hat x&=\Pi_X\bigl(x-T(c+A^\top\hat y)\bigr).
\end{align*}
Indeed, $g^*=\delta_C$, so Moreau's identity
\cite[Theorem~2.1]{combettes2018} gives
\begin{equation}\label{eq:dualproj}
 \prox_g^{E^{-1}}(t)
 =t-E\prox_{g^*}^{E}(E^{-1}t)
 =t-E\Pi_C(E^{-1}t).
\end{equation}
Since $X$ and $C$ are boxes and $T$ and $E$ are diagonal, the
projections in these expressions reduce to coordinatewise clipping.
For example, if $C_j=(-\infty,b_j]$, then
\[
 \hat y_j=\max\{0,\,y_j+\eta_j((Av)_j-b_j)\},
\]
whereas if $C_j=\{b_j\}$, then
\[
 \hat y_j=y_j+\eta_j((Av)_j-b_j).
\]

Let $\mathcal P(z)=(\hat x,\hat y)$ denote the predictor--corrector
mapping. We consider the relaxed iteration
\begin{equation}\label{eq:relaxed}
 z^+=z+r\bigl(\mathcal P(z)-z\bigr),\qquad r>0.
\end{equation}
For $r=1$, we recover the PDFP iteration for \eqref{eq:saddle}. For $r>1$, the relaxed iterate need not belong to $X\times Y$, although $v,\hat x\in X$ and $\hat y\in Y$.

Condat et al.~\cite[Theorem~4.4]{condatsurvey} establish convergence of the relaxed PDFP method when the proximal mapping of the primal objective is affine. In the setting of \eqref{eq:pc}, their result permits any fixed $r\in(0,2)$. They also ask whether the relaxed iteration converges without this assumption.

For general LPs, convergence can fail for some values of $r$ in this range. Consider
\[
 \min_{x\in[-1,1]}\max_{y\in\R}xy.
\]
For any fixed $r\in(\sqrt{2},2)$, take $T=1$ and $E=2/r^2$. Then $TE<1$, but direct substitution into \eqref{eq:pc}--\eqref{eq:relaxed}, starting at $(1,0)$, gives the periodic orbit 
\[
(1,0) \to (1-2/r,2/r) \to (-1,0) \to (2/r-1,-2/r) \to (1,0).
\]
Thus even for this LP, no fixed $r\in(\sqrt{2},2)$ guarantees convergence for all positive step sizes satisfying $TE<1$.

We therefore choose $r$ at each iteration using the proximal updates. This allows values of $r$ close to $2$ without additional matrix--vector products and guarantees convergence even when $\prox_f^{T^{-1}}$ is nonlinear.

Throughout this section, fix $T,E$ such that
\begin{equation}\label{eq:metric}
 M=\diag(T^{-1},E^{-1}),\qquad
 \|E^{1/2}AT^{1/2}\|_2\le\kappa<1.
\end{equation}
For the predictor and unrelaxed iterate in \eqref{eq:pc}, define
\begin{align}
 d_x&=\hat x-x,\qquad d_y=\hat y-y,\qquad d=(d_x,d_y),\notag\\
 D&=\|d\|_M^2,\qquad
 Q=\langle\hat x-v,\,T^{-1}(x-v)+A^\top d_y\rangle.
 \label{eq:DC}
\end{align}
Here $D$ is the squared length of the unrelaxed step in the $M$-norm.
The dual update uses $v$, but the primal step ends at $\hat x$. The term $Q$ accounts for the difference between $v$ and $\hat x$ in the following inequality.
In particular, if $v=\hat x$, then $Q=0$.

In Lemma~\ref{lem:gap} and Theorem~\ref{thm:fejer}, $f$ and $g$ may be arbitrary proper closed convex functions on $\R^n$ and $\R^m$, respectively, with $\Lagr(x,y)=f(x)+y^\top Ax-g(y)$.
\begin{lemma}\label{lem:gap}
For any $z'=(x',y')\in\operatorname{dom}f\times\operatorname{dom}g$
and any $r>0$,
\begin{equation}\label{eq:one_step}
 2r\bigl[\Lagr(v,y')-\Lagr(x',\hat y)\bigr]
 \le \|z-z'\|_M^2-\|z^+-z'\|_M^2
       -r\bigl[(2-r)D+2Q\bigr].
\end{equation}
Moreover,
\begin{equation}\label{eq:Cbound}
 Q\ge -\frac14\|d_x-TA^\top d_y\|_{T^{-1}}^2
   \ge -\frac{1+\kappa^2}{4}D.
\end{equation}
\end{lemma}
\begin{proof}
We use the standard optimality condition for the proximal mapping
\begin{equation}\label{eq:prox-opt-app}
 s=\prox_h^H(a)\quad\Longleftrightarrow\quad H(a-s)\in\partial h(s),
\end{equation}
and the nonexpansiveness of $\prox_h^H$ in the $H$-norm. See \cite[Eq.~(1.14), Theorems~1.3--1.4]{combettes2018} after a linear change of coordinates. The optimality conditions for $v$, $\hat y$ and $\hat x$ are
\begin{align*}
 T^{-1}(x-v)-A^\top y&\in\partial f(v),\\
 E^{-1}(y-\hat y)+Av&\in\partial g(\hat y),\\
 T^{-1}(x-\hat x)-A^\top\hat y&\in\partial f(\hat x).
\end{align*}
We apply the subgradient inequality at $\hat x$, $\hat y$ and $v$ to bound $f(x')$, $g(y')$ and $f(\hat x)$ from below, respectively. Thus
\begin{align*}
 f(\hat x)-f(x')
 &\le\ip{\hat x-x'}{T^{-1}(x-\hat x)-A^\top\hat y},\\
 g(\hat y)-g(y')
 &\le\ip{\hat y-y'}{E^{-1}(y-\hat y)+Av},\\
 f(v)-f(\hat x)
 &\le\ip{v-\hat x}{T^{-1}(x-v)-A^\top y}.
\end{align*}
When we add these inequalities and include the bilinear terms in $\Lagr(v,y')-\Lagr(x',\hat y)$,
the terms involving $A$ combine to
\[
 \ip{A(v-\hat x)}{\hat y-y}
 =-\ip{\hat x-v}{A^\top d_y}.
\]
Combining this expression with the remaining terms gives
\begin{align*}
 \Lagr(v,y')-\Lagr(x',\hat y)
 &\le-\ip{x-x'}{T^{-1}d_x}-\norm{d_x}{T^{-1}}^2\\
 &\quad-\ip{y-y'}{E^{-1}d_y}-\norm{d_y}{E^{-1}}^2\\
 &\quad-\ip{\hat x-v}{T^{-1}(x-v)+A^\top d_y}\\
 &=-\ip{z-z'}{Md}-D-Q.
\end{align*}
Since $z^+=z+rd$,
\[
 -2r\ip{z-z'}{Md}
 =\norm{z-z'}{M}^2-\norm{z^+-z'}{M}^2+r^2D.
\]
Multiplying the preceding inequality by $2r$ and using this identity proves \eqref{eq:one_step}. To bound $Q$, let
$e=\hat x-v$. Since $x-v=e-d_x$, completing the square gives
\begin{align*}
 Q&=\norm{e}{T^{-1}}^2-\ip{e}{T^{-1}d_x-A^\top d_y}\\
  &=\norm{e-\tfrac12(d_x-TA^\top d_y)}{T^{-1}}^2
       -\tfrac14\norm{d_x-TA^\top d_y}{T^{-1}}^2.
\end{align*}
By \eqref{eq:metric},
\[
 \norm{TA^\top d_y}{T^{-1}}
 =\norm{T^{1/2}A^\top E^{1/2}E^{-1/2}d_y}{2}
 \le\kappa\norm{d_y}{E^{-1}}.
\]
Thus, with $a=\norm{d_x}{T^{-1}}$ and
$b=\norm{d_y}{E^{-1}}$,
\[
 \norm{d_x-TA^\top d_y}{T^{-1}}^2
 \le(a+\kappa b)^2\le(1+\kappa^2)(a^2+b^2).
\]
This proves both inequalities in \eqref{eq:Cbound}.
\end{proof}

Take $z'$ to be a saddle point in \eqref{eq:one_step}. The left-hand
side is nonnegative, so the squared distance to $z'$ in the $M$-norm decreases by at
least $r[(2-r)D+2Q]$. For $D>0$, this lower bound is positive whenever
$r<2+2Q/D$. By \eqref{eq:Cbound}, $2+2Q/D>1$.
We choose $r$ below the smaller of $2$ and $2+2Q/D$. More precisely, for $\epsilon\in(0,1)$, we set
\begin{equation}\label{eq:rule}
 r=1+(1-\epsilon)\min\left\{1,1+\frac{2Q}{D}\right\}.
\end{equation}
If $D=0$, set $r=1$. By \eqref{eq:Cbound},
$1+2Q/D\ge(1-\kappa^2)/2>0$ whenever $D>0$. Thus
\begin{equation}\label{eq:relax-range}
 1+\frac{(1-\epsilon)(1-\kappa^2)}2\le r\le2-\epsilon
 \qquad(D>0).
\end{equation}
For $D>0$, the rule sets $r=2-\epsilon$ if $Q\ge0$. The parameter remains close to $2-\epsilon$ when $Q/D$ is slightly negative. Computing $Q$ requires only vector operations in addition to the products already needed by \eqref{eq:pc} (Section~\ref{sec:impl}).

\begin{theorem}\label{thm:fejer}
Suppose that \eqref{eq:metric} holds and $\Z\ne\varnothing$. Let
$\{z^k\}$ be generated by \eqref{eq:pc}, \eqref{eq:relaxed} and
\eqref{eq:rule}. Then, for every $z^\star\in\Z$,
\begin{equation}\label{eq:fejer}
 \|z^{k+1}-z^\star\|_M^2
 \le \|z^k-z^\star\|_M^2
 -\frac{\epsilon(1-\kappa^2)}{2}
  \|\mathcal P(z^k)-z^k\|_M^2.
\end{equation}
Moreover, $\{z^k\}$ converges to an element of $\Z$.
\end{theorem}
\begin{proof}
If $D>0$, let $h=1+2Q/D$. By Lemma~\ref{lem:gap},
$h\ge(1-\kappa^2)/2>0$, and by \eqref{eq:rule},
$1\le r\le2-\epsilon$. Moreover,
\[
 (2-r)D+2Q
 =D\bigl[h-(1-\epsilon)\min\{1,h\}\bigr]
 \ge\epsilon hD
 \ge\frac{\epsilon(1-\kappa^2)}2D.
\]
For every saddle point $z^\star=(x^\star,y^\star)\in\Z$, we have $\Lagr(v,y^\star)-\Lagr(x^\star,\hat y)\ge0$. Substitute
$z'=z^\star$ in \eqref{eq:one_step}, drop this nonnegative term, and use
$r\ge1$ to obtain \eqref{eq:fejer}. If $D=0$, then $z^+=z$
and the same inequality holds.

The sequence $\{z^k\}$ is bounded. Summing \eqref{eq:fejer} over $k$, we find
\[
 \frac{\epsilon(1-\kappa^2)}2\sum_{k=0}^{\infty}
       \norm{\mathcal P(z^k)-z^k}{M}^2
 \le\norm{z^0-z^\star}{M}^2.
\]
Thus $\mathcal P(z^k)-z^k\to0$. Since the three proximal maps are continuous, so is $\mathcal P$. To identify its fixed points, suppose $\mathcal P(z)=z$. Then $\hat x=x$ and
$\hat y=y$. Since $\hat y=y$, both $v$ and $\hat x$ equal $\prox_f^{T^{-1}}(x-TA^\top y)$, so $v=\hat x=x$.
The optimality conditions for $v$, $\hat y$ and $\hat x$ reduce to \eqref{eq:kkt}. Conversely,
\eqref{eq:kkt} and \eqref{eq:prox-opt-app} imply $v=\hat x=x$ and $\hat y=y$.
Therefore $\operatorname{Fix}\mathcal P=\Z$.

Thus every cluster point of $\{z^k\}$ belongs to $\Z$. Since the Lagrangian is convex in $x$ and concave in $y$, the set $\Z$ of saddle points is closed and convex. The finite-dimensional Fej\'er convergence criterion \cite[Fact~2.1(viii)]{fejer2015} now implies that the sequence converges to a point in $\Z$.

\end{proof}

For $r_k=1$, \eqref{eq:fejer} also follows from Lemma~\ref{lem:gap}, since $D+2Q\ge (1-\kappa^2)D/2$.

For the LP \eqref{eq:lp}, we apply the standard error bound for polyhedral mappings \cite[Theorem~3D.1]{dontchev2009} to $\mathcal P-I$. Combining the error bound with \eqref{eq:fejer} shows that $\dist_M(z^k,\Z)$ converges linearly to zero.
\begin{proposition}[Linear convergence in distance for LP]\label{prop:linear}
For the LP \eqref{eq:lp}, under the assumptions of
Theorem~\ref{thm:fejer}, there exists $\rho\in(0,1)$ such that
\[
 \dist_M(z^k,\Z)\le \rho^k\dist_M(z^0,\Z)
 \qquad(k\ge0).
\]
The factor $\rho$ may depend on the problem data, $T,E$, $\epsilon$, and $z^0$.
\end{proposition}
See Appendix~\ref{app:proof-linear}.

\subsection{Averaging}
When $r>1$, the relaxed iterate may lie outside $\operatorname{dom}f\times\operatorname{dom}g$. The predictor $v^k$ and the corrector $\hat x^k$ both belong to the domain of $f$. We average the predictor together with $\hat y^k$ because these are the two quantities that appear on the left-hand side of \eqref{eq:one_step}. Summing \eqref{eq:one_step} over the iterations leads to the weights $r_k$. For $N\ge1$, define
\[
 W_N=\sum_{k=0}^{N-1}r_k,\qquad
 \bar x_N=\frac1{W_N}\sum_{k=0}^{N-1}r_kv^k,\qquad
 \bar y_N=\frac1{W_N}\sum_{k=0}^{N-1}r_k\hat y^k,
 \qquad \bar z_N=(\bar x_N,\bar y_N).
\]
For the LP \eqref{eq:lp}, $\bar x_N\in X$ and $\bar y_N\in Y$ by convexity.
\begin{corollary}\label{cor:ergodic}
Suppose that \eqref{eq:metric} holds and that we use \eqref{eq:rule} or set $r_k=1$ for all $k$. Then, for every $z'=(x',y')\in\operatorname{dom}f\times\operatorname{dom}g$,
\begin{equation}\label{eq:ergodic}
 \Lagr(\bar x_N,y')-\Lagr(x',\bar y_N)
 \le \frac{\|z^0-z'\|_M^2}{2W_N}
 \le \frac{\|z^0-z'\|_M^2}{2N}.
\end{equation}
\end{corollary}

See Appendix~\ref{app:proof-ergodic} for the proof. For any bounded set $S\subseteq\operatorname{dom}f\times\operatorname{dom}g$, the primal--dual gap of $\bar z_N$ over $S$ is the supremum of the left-hand side of \eqref{eq:ergodic} over $z'\in S$. Since $\|z^0-z'\|_M$ is bounded on $S$, this gap is $O(1/N)$.

\begin{algorithm}[!htbp]
\caption{Relaxed predictor--corrector method with averaging}\label{alg:papc}
\begin{algorithmic}[1]
\Require $z^0=(x^0,y^0)$, $T,E$, $\epsilon\in(0,1)$, $N\ge1$
\State $W_0\gets0$, $\bar z_0\gets0$
\For{$k=0,\ldots,N-1$}
    \State $v^k\gets\prox_f^{T^{-1}}(x^k-TA^\top y^k)$
    \State $\hat y^k\gets\prox_g^{E^{-1}}(y^k+EAv^k)$
    \State $\hat x^k\gets\prox_f^{T^{-1}}(x^k-TA^\top\hat y^k)$
    \State Compute $D_k,Q_k$ from \eqref{eq:DC}
    \State $\displaystyle r_k\gets\begin{cases}
      1+(1-\epsilon)\min\{1,1+2Q_k/D_k\},&D_k>0,\\
      1,&D_k=0
    \end{cases}$
    \State $z^{k+1}\gets (1-r_k)z^k+r_k\hat z^k$
    \State $W_{k+1}\gets W_k+r_k$
    \State $\displaystyle\bar z_{k+1}\gets
      \frac{W_k\bar z_k+r_k(v^k,\hat y^k)}{W_{k+1}}$
\EndFor
\State \Return $z^N,\ \hat z^{N-1},\ \bar z_N$
\end{algorithmic}
\end{algorithm}

\subsection{Distance bounds and the effect of relaxation on averaging}\label{sec:local}
For the LP \eqref{eq:lp}, we combine \eqref{eq:ergodic} with Hoffman's error bound \cite{hoffman} to show that the distance from $\bar z_N$ to $\Z$ is $O(1/N)$.

\begin{proposition}\label{prop:localcancel}
Consider the LP \eqref{eq:lp} with $\Z\ne\varnothing$ and fixed $T,E$ satisfying
\eqref{eq:metric}. Choose $r_k$ according to \eqref{eq:rule} or set $r_k=1$ for all $k$.
For every bounded set of initial points, there exists
$C_{\mathrm{av}}>0$ such that
\begin{equation}\label{eq:localavg}
 \dist_M(\bar z_N,\Z)
 \leq \frac{C_{\mathrm{av}}}{W_N}\dist_M(z^0,\Z).
\end{equation}
\end{proposition}

See Appendix~\ref{app:proof-cancel} for the proof. For any initial point
in the bounded set of the proposition, restarting from the weighted
average once $W_N\geq 2C_{\mathrm{av}}$ reduces the distance to $\Z$
by at least half.

The following scalar example illustrates how over-relaxation
can improve the accuracy of the weighted average even when
it slows the convergence of the last iterate. Consider the problem
\[
 \min_{x\in\R}\max_{y\in\R} sxy,
 \qquad 0<s<1,
\]
with unit step sizes and unique saddle point $(0,0)$. The updates \eqref{eq:pc} become
\begin{equation}\label{eq:localpc}
 v=x-sy,\qquad \hat y=y+sv,\qquad \hat x=x-s\hat y.
\end{equation}
The eigenvalues of the relaxed mapping are
\begin{equation}\label{eq:modal}
 \lambda_\pm(r)=1-rs^2\pm irs\sqrt{1-s^2},
 \qquad
 |\lambda_\pm(r)|=\sqrt{1-r(2-r)s^2}.
\end{equation}
Although $r=1$ minimizes the modulus of the eigenvalues, it need
not minimize the error of the weighted average. Indeed, summing
the relaxed updates obtained from \eqref{eq:localpc} gives
\begin{equation}\label{eq:telescoping}
 \|\bar z_N\|_2
 =\frac{\|z^N-z^0\|_2}{sW_N}.
\end{equation}
After approximately one oscillation, $z^N$ may return close to $z^0$, making the numerator in \eqref{eq:telescoping} small. Thus the average can be accurate even if the last iterate remains far from the saddle point.

For the adaptive rule \eqref{eq:rule}, we have
$Q=sd_xd_y$ and $D=d_x^2+d_y^2$. Away from the saddle point, these identities imply
\begin{equation}\label{eq:nearreflect}
 2-\epsilon-(1-\epsilon)s\leq r_k\leq2-\epsilon.
\end{equation}
Fix $\epsilon\in(0,1)$ and let
\[
 z^0=(1,0),\qquad
 N_s=\left\lfloor\frac{2\pi}{(2-\epsilon)s}\right\rfloor.
\]
As $s\to0$, adaptive relaxation yields
\[
 \|z^{N_s}\|_2\to1,
 \qquad
 \|\bar z_{N_s}\|_2=O(s).
\]
In contrast, if $\bar z_{N_s}^{(1)}$ denotes the average obtained
with $r_k=1$ over the same number of iterations, then
\[
 \lim_{s\to0}\|\bar z_{N_s}^{(1)}\|_2
 =\frac{2-\epsilon}{\pi}
   \sin\left(\frac{\pi}{2-\epsilon}\right)>0.
\]
See Appendix~\ref{app:local} for the derivation. In this example, cancellation over approximately one oscillation gives a much more accurate weighted average with over-relaxation, even though the last iterate converges more slowly. See Appendix~\ref{app:illustrations} for numerical examples.

\section{Adaptive step sizes and restarts}\label{sec:restart}
The preceding analysis uses fixed step sizes. In practice, the relative magnitudes of primal and dual updates change as variables approach their bounds. We therefore adjust the step sizes at restarts and keep them fixed between restarts. The example above compares the last relaxed iterate with the weighted average. Since the relaxed iterate can leave $X\times Y$ when $r>1$, we restart from a point on the segment joining the unrelaxed iterate $\hat z^k$ and the weighted average $\bar z_{k+1}$. Both endpoints lie in $X\times Y$.

\subsection{Diagonal step sizes}\label{sec:metric}
We choose step sizes that we can adjust for individual rows and columns while preserving \eqref{eq:metric}. Let $0<\kappa<1$ and choose positive weights $w\in\R^n_{++}$, $\omega\in\R^m_{++}$ and $\sigma>0$. Define
\begin{equation}\label{eq:diag}
 \tau_i=\frac{\sigma\kappa w_i}{\sum_j|A_{ji}|\omega_j},\qquad
 \eta_j=\frac{\kappa\omega_j}{\sigma\sum_i|A_{ji}|w_i}.
\end{equation}

We assume that $A$ has no zero rows or columns. Formula \eqref{eq:diag} is the weighted diagonal preconditioner of Chambolle and Pock \cite[Lemma~5.5]{chambollepock2016}, with primal weights $w$ and dual weights $\omega$. We multiply their primal steps by $\sigma$ and divide their dual steps by $\sigma$, then multiply both by $\kappa$. Their lemma gives
\begin{equation}\label{eq:metric-bound}
 \|E^{1/2}AT^{1/2}\|_2\le\kappa
 \qquad\text{for every positive }w,\omega,\sigma.
\end{equation}
For $w=\mathbf1$ and $\omega=\mathbf1$, \eqref{eq:diag} reduces to the diagonal preconditioner in \cite{pc}, up to the scalar factors $\sigma$ and $\kappa$. Increasing $w_i$ increases $\tau_i$ and decreases $\eta_j$ for every $j$ with $A_{ji}\ne0$. Similarly, increasing $\omega_j$ increases $\eta_j$ and decreases $\tau_i$ for every $i$ with $A_{ji}\ne0$. We can make these adjustments without violating \eqref{eq:metric-bound}.

\subsection{Restart criterion}
At the beginning of each outer iteration $e$, set $z^0=z_e$ and generate the inner iterates as in Algorithm~\ref{alg:papc}, with fixed matrices $T,E$. Let $k$ denote the inner iteration index, starting at zero, and $N$ the total number of iterations. At a restart we select the new initial point $z_{e+1}$ from the line segment between the unrelaxed iterate $\hat z^k$ and the weighted average $\bar z_{k+1}$:

\begin{equation}\label{eq:restart-candidates}
 \mathcal C_k=\{(1-t)\hat z^k+t\bar z_{k+1}:t\in\Theta_k\},
 \qquad \{0,1\}\subseteq\Theta_k\subseteq[0,1],\quad \Theta_k\text{ closed}.
\end{equation}
If $\Theta_k=\{0,1\}$, only the two endpoints are candidates.

Following the restart strategy of PDLP and HPR-LP \cite{pdlp21,pdlp25,hpr}, define the residual
\begin{equation}\label{eq:restart-merit}
 m_k=\sqrt{\|\mathcal P(z^k)-z^k\|_M^2-\|A^\top d_y^k\|_T^2},
 \qquad d_y^k=\hat y^k-y^k.
\end{equation}
By \eqref{eq:metric}, $m_k$ is well defined and $m_k=0$ if and only if $z^k\in\Z$. Let $\mathcal K$ be the set of iterations at which we check the restart conditions, and let $k_0=\min\mathcal K$. For $k\in\mathcal K$, let $k'$ denote the index of the previous restart check, if any. We propose a restart whenever the outer iteration has reached a prescribed minimum length and at least one of the following conditions holds:
\begin{equation}\label{eq:restart-trigger}
 m_k\le\alpha_s m_{k_0},\qquad
 m_k\le\alpha_n m_{k_0}\ \text{and}\ m_k>m_{k'},\qquad
 k+1\ge\alpha_\ell N
\end{equation}
where $0<\alpha_s<\alpha_n<1$ and $0<\alpha_\ell<1$. The first condition lets us update the step sizes once the residual has decreased sufficiently. The second applies only if there was a previous check and lets us restart earlier if the residual begins to rise after a more modest decrease. The third condition holds when at least a fraction $\alpha_\ell$ of all inner iterations have occurred since the last restart. It lets us reconsider the step sizes even when the residual decreases slowly.

\subsection{Selection and acceptance of restart points}
Since $m_k$ depends on the step sizes, it can change at a restart even if the iterate remains the same. To measure progress across restarts, we choose positive diagonal matrices $T_{\rm ref},E_{\rm ref}$ and keep them fixed. Define
\begin{align*}
 F_{\rm ref}(z)&=\begin{pmatrix}
 x-\prox_f^{T_{\rm ref}^{-1}}(x-T_{\rm ref}A^\top y)\\
 y-\prox_g^{E_{\rm ref}^{-1}}(y+E_{\rm ref}Ax)
 \end{pmatrix},\\
 R_{\rm ref}(z)&=\|F_{\rm ref}(z)\|_{M_{\rm ref}},\qquad
 M_{\rm ref}=\diag(T_{\rm ref}^{-1},E_{\rm ref}^{-1}).
\end{align*}
By \eqref{eq:kkt}, $R_{\rm ref}(z)=0$ if and only if $z\in\Z$. Let $R_e$ denote the same residual with the current $T,E$ replacing $T_{\rm ref},E_{\rm ref}$. We choose the candidate
\begin{equation}\label{eq:choose-restart}
 z_c\in\begin{cases}
 \arg\min_{z\in\mathcal C_k}R_e(z),&e<e_0,\\
 \arg\min_{z\in\mathcal C_k}R_{\rm ref}(z),&e\ge e_0,
 \end{cases}
\end{equation}
where $e_0$ is the prescribed number of initial restarts. For $e<e_0$, accept $z_c$ unconditionally. For $e\ge e_0$, accept $z_c$ only if
\begin{equation}\label{eq:reference}
 R_{\rm ref}(z_c)\le\beta\max_{\max(0,e-L+1)\le j\le e}R_{\rm ref}(z_j),
 \qquad 0<\beta<1,\quad L\in\mathbb N,\ L\ge1.
\end{equation}
If $z_c$ is accepted, set $z_{e+1}=z_c$, change the step sizes as described below, and start a new weighted average. Otherwise, continue the current outer iteration. The sequence $R_{\rm ref}(z_e)$ need not decrease monotonically. Once we enforce \eqref{eq:reference}, consider the maximum of $R_{\rm ref}(z_j)$ over $\max(0,e-L+1)\le j\le e$. After $L$ more accepted restarts, this maximum is at most $\beta$ times its value before those restarts.

\subsection{Updating the step sizes}\label{sec:adaptation}
After accepting $z_{e+1}$, let $z_e=(x,y)$, $z_{e+1}=(x',y')$, and $(\Delta x,\Delta y)=(x'-x,y'-y)$. We first adjust $\sigma$ to balance the changes in $x$ and $y$. We then update $w_i$ according to how close $x_i'$ is to its bounds and $\omega_j$ according to the change in $y_j$. We reconstruct $T$ and $E$ from \eqref{eq:diag} only after these updates.

\subsubsection{Primal--dual scaling}
Let $T_0=T/\sigma$ and $E_0=\sigma E$. Following PDLP and HPR-LP \cite{pdlp21,pdlp25,hpr}, define
\begin{equation}\label{eq:sigma-target}
 \widehat\sigma=\frac{\|\Delta x\|_{T_0^{-1}}}{\|\Delta y\|_{E_0^{-1}}},
\end{equation}
when both norms are positive. When $\sigma=\widehat\sigma$, we have $\|\Delta x\|_{T^{-1}}=\|\Delta y\|_{E^{-1}}$. Equivalently, $\widehat\sigma$ minimizes $\sigma^{-1}\|\Delta x\|_{T_0^{-1}}^2+\sigma\|\Delta y\|_{E_0^{-1}}^2$ for fixed $T_0,E_0$. If either norm vanishes, keep $\sigma$ unchanged.

We use a smoothed version of \eqref{eq:sigma-target}, incorporating values of $\sigma$ from earlier iterations as in HPR-LP \cite{hpr}. The numerical update is specified in Section~\ref{sec:sigma-implementation}.

Changing $\sigma$ balances the primal and dual directions, but leaves the scaled matrix $E^{1/2}AT^{1/2}$ unchanged. Moreover, for fixed $r$, the Jacobians of the iteration for different values of $\sigma>0$ are similar whenever the linear parts of the three projections remain unchanged. Indeed, the substitutions $\delta x=\sqrt\sigma\,\delta u$ and $\delta y=\sigma^{-1/2}\delta v$ in the linearized iteration eliminate $\sigma$. Thus changing $\sigma$ alone leaves the eigenvalues of the Jacobian unchanged within that region. By adjusting $w$ and $\omega$, we can change the singular values of $E^{1/2}AT^{1/2}$. In the scalar example, the sole singular value is $s$, which determines the rate in \eqref{eq:modal} for fixed $r$.

\subsubsection{Column weights}
Once a primal update reaches a variable's lower or upper bound, increasing the step size further does not change the projected value. We therefore reduce the weight of the corresponding column. We work with an equivalent LP in which all finite lower bounds are zero and variables with only an upper bound have been negated and translated. Let $s=c+A^\top y'$ be the reduced cost vector. For $i$ with both bounds finite, define
\[
 d_i=\begin{cases}(x'_i)_+,&s_i\ge0,\\ (u_i-x'_i)_+,&s_i<0,\end{cases}
 \qquad a_i=|s_i|.
\]
For a variable with only a lower bound, set $d_i=(x'_i)_+$ and $a_i=(s_i)_+$. Let $\sigma^+$ denote the updated value of $\sigma$. With $\gamma_i=\kappa/\sum_j|A_{ji}|\omega_j$, set
\begin{equation}\label{eq:column-target}
 \widehat w_i=\max\left\{w_{\min},\frac{d_i}{d_i+\sigma^+\gamma_i a_i}\right\}.
\end{equation}
Set $\widehat w_i=1$ when the denominator vanishes or the variable is free. For $0<w_{\min}\le1$ and $\alpha_w\in(0,1]$, update
\begin{equation}\label{eq:column-update}
 w_i^+=\Pi_{[w_{\min},1]}\left(w_i^{1-\alpha_w}\widehat w_i^{\alpha_w}\right).
\end{equation}
For a variable with two finite bounds and $s_i\ne0$, $\sigma^+\gamma_i a_i$ is the distance variable $i$ would move before projection if $w_i=1$, and $d_i$ measures the distance to the bound in the direction of that step. If $d_i$ is small relative to $\sigma^+\gamma_i a_i$, $\widehat w_i$ is small. By \eqref{eq:diag}, decreasing $w_i$ reduces the contribution of column $i$ to the denominator of $\eta_j$ for each row $j$ with $A_{ji}\ne0$. The update thus allows larger dual steps in rows involving a primal variable close to its bound.

\subsubsection{Row weights}
By \eqref{eq:diag}, increasing $\omega_j$ allows a larger step in $y_j$. We use the following heuristic to choose the row weights. We favor rows for which $y_j$ has changed more between restarts relative to the initial weight $\omega_j^0$. Define
\[
 h_j=\frac{|\Delta y_j|}{\omega_j^0},\qquad h_{\rm rms}=\sqrt{\frac1m\sum_j h_j^2}.
\]
If $h_{\rm rms}>0$, choose a constant $\delta>0$ and set
\begin{equation}\label{eq:row-target}
 t_j=\max\{h_j/h_{\rm rms},\delta\},\qquad
 \frac{\widehat\omega_j}{\omega_j^0}=
 \Pi_{[\omega_{\min},\omega_{\max}]}\left(\frac{t_j}{(\prod_{l=1}^m t_l)^{1/m}}\right).
\end{equation}
For $\alpha_\omega\in(0,1]$ and $F_\omega\ge1$, the update is
\begin{equation}\label{eq:row-update}
 \omega_j^+=\omega_j^0\Pi_{[\omega_{\min},\omega_{\max}]}
 \left(\frac{\omega_j}{\omega_j^0}\exp\left(\alpha_\omega
 \Pi_{[-\log F_\omega,\log F_\omega]}\left(\log\frac{\widehat\omega_j}{\omega_j}\right)\right)\right).
\end{equation}
If $h_{\rm rms}=0$, set $\omega^+=\omega$. Dividing the $t_j$ by their geometric mean removes any common scale factor before clipping. The inner projection in \eqref{eq:row-update} limits the change at a single restart, and the outer projection keeps the weights bounded. Finally, substitute $\sigma^+,w^+,\omega^+$ into \eqref{eq:diag}.

\subsection{PAPC-LP}
Algorithm~\ref{alg:solver} combines the iteration, the restart criterion and the step-size updates. The maximum number of restarts $e_{\max}$ can be infinite. The remaining inputs are the relaxation, restart and adaptation parameters, the stopping tolerance and time limits. Whenever we check the stopping criterion, we evaluate the accuracy of the unrelaxed iterate $\hat z^k$ and the weighted average $\bar z_{k+1}$ in the original LP and save the point with the smallest residual so far as $z_{\rm best}$. The accuracy measure $R_{\rm KKT}$ and tolerance $\varepsilon_{\rm KKT}$ are defined in Section~\ref{sec:accuracy}. In the pseudocode, we evaluate $R_{\rm KKT}$ using $\hat\lambda$ for the unrelaxed iterate and $\bar\lambda$ for the weighted average, as defined in \eqref{eq:raw-lambda} and \eqref{eq:avg-lambda}, respectively. If a time limit is reached, the algorithm returns $z_{\rm best}$.

\begin{algorithm}[H]
\small
\caption{PAPC-LP}\label{alg:solver}
\begin{algorithmic}[1]
\Require $z_0$, initial weights $\sigma,w,\omega$, reference matrices $T_{\rm ref},E_{\rm ref}$, relaxation, restart and adaptation parameters, stopping tolerance and time limits
\State $N\gets0$, $z_{\rm best}\gets z_0$
\For{$e=0,1,\ldots$}
    \State Compute $T,E$ by \eqref{eq:diag}
    \State $z^0\gets z_e$, $W_0\gets0$, $\bar z_0\gets0$
    \For{$k=0,1,\ldots$}
        \State Compute $v^k,\hat z^k,r_k$ by \eqref{eq:pc}, \eqref{eq:DC}, \eqref{eq:rule}
        \State $z^{k+1}\gets(1-r_k)z^k+r_k\hat z^k$
        \State $W_{k+1}\gets W_k+r_k$, $N\gets N+1$
        \State $\displaystyle\bar z_{k+1}\gets
            \frac{W_k\bar z_k+r_k(v^k,\hat y^k)}{W_{k+1}}$
        \If{$k\in\mathcal K$}
            \State Set $z_{\rm best}$ to a point minimizing $R_{\rm KKT}$ among $z_{\rm best},\hat z^k,\bar z_{k+1}$
            \If{$R_{\rm KKT}(z_{\rm best})<\varepsilon_{\rm KKT}$}
                \State \Return $z_{\rm best}$
            \EndIf
            \State Compute $m_k$ by \eqref{eq:restart-merit}
            \If{$e<e_{\max}$, the minimum length is reached, and at least one condition in \eqref{eq:restart-trigger} holds}
                \State Compute $z_c$ by \eqref{eq:restart-candidates}, \eqref{eq:choose-restart}
                \If{$e<e_0$ or \eqref{eq:reference} holds}
                    \State $z_{e+1}\gets z_c$
                    \State Update $\sigma,w,\omega$ as in Section~\ref{sec:adaptation}
                    \State \textbf{break}
                \EndIf
            \EndIf
        \EndIf
        \If{a time limit has been reached}
            \State \Return $z_{\rm best}$
        \EndIf
    \EndFor
\EndFor
\end{algorithmic}
\end{algorithm}

\paragraph{Convergence.}
Even if $\|E^{1/2}AT^{1/2}\|_2\le\kappa$ in every outer iteration, this inequality alone does not guarantee convergence when the step sizes change. We use \eqref{eq:reference} to control the residuals $R_{\rm ref}(z_e)$ at restart points.
\begin{theorem}[Convergence of the restarted method]\label{prop:restarts}
Consider the LP \eqref{eq:lp} with $\Z\ne\varnothing$. In each outer iteration, assume the conditions of Theorem~\ref{thm:fejer} with common $\kappa<1$ and $\epsilon>0$. Let $M_e$ denote the metric in outer iteration $e$ and suppose
\[
 \underline m I\preceq M_e\preceq\overline m I
 \quad\text{for fixed }0<\underline m\le\overline m<\infty.
\]
At each accepted restart, choose $z_{e+1}\in\mathcal C_k$ as in \eqref{eq:restart-candidates}. Suppose either that finitely many restarts are accepted, or that infinitely many are accepted and all but finitely many of them satisfy \eqref{eq:reference}, with fixed $\beta\in(0,1)$ and finite window length $L$. If the algorithm runs indefinitely in exact arithmetic, then $z^k$, $\hat z^k$ and $\bar z_{k+1}$, taken in the order in which they are generated across outer iterations, converge to the same saddle point $z^\star$. If infinitely many restarts are accepted, then $z_e\to z^\star$.
\end{theorem}
See Appendix~\ref{app:proof-restarts}. For fixed $A$ without zero rows or columns, positive lower and finite upper bounds on $w,\omega,\sigma$ imply $\underline m I\preceq M_e\preceq\overline m I$ for some $0<\underline m\le\overline m<\infty$ independent of $e$. The theorem also applies when the number of restarts is capped, since the metric is fixed in the final outer iteration. 

\section{Implementation}\label{sec:impl}
\subsection{Two matrix--vector multiplications per iteration}
A direct evaluation of \eqref{eq:pc} appears to require three matrix--vector multiplications. In fact, the product $A^\top y^k$ can be recovered from the preceding iteration. Let $s^k=c+A^\top y^k$ and $\hat s^k=c+A^\top\hat y^k$. By \eqref{eq:relaxed},
\[
 s^{k+1}=(1-r_k)s^k+r_k\hat s^k.
\]
Given $s^k$, we only need to compute $Av^k$ and $A^\top\hat y^k$. The two primal projections use $s^k$ and $\hat s^k$, respectively, and the term $Q$ in \eqref{eq:DC} can be evaluated as
\[
 Q=\langle\hat x^k-v^k,T^{-1}(x^k-v^k)+\hat s^k-s^k\rangle.
\]
Thus the inner iteration needs one multiplication by $A$ and one by $A^\top$, and $O(m+n)$ additional operations, including relaxation and averaging. At restarts and periodically within an outer iteration, we recompute $A^\top y^k$ to limit the accumulation of rounding errors. Additional products are used to evaluate the stopping criterion and the restart candidates. For points on the segment \eqref{eq:restart-candidates}, we compute $Ax$ and $A^\top y$ by linearly interpolating their values at the endpoints.

\subsection{Preprocessing and scaling}
We eliminate fixed variables and empty columns, check empty rows for infeasibility, and remove unconstrained rows. To apply the update of the column weights in Section~\ref{sec:adaptation}, we first replace each variable with only an upper bound by its negative and shift variables with finite lower bounds to make the lower bounds zero. These transformations change the objective by at most an additive constant, which we use to evaluate the original objective. We then apply ten iterations of Ruiz equilibration \cite{ruiz} to the constraint matrix, rescaling the objective and bounds accordingly. We do not split free variables or apply further global normalization.

The matrix is stored in CSR and CSC formats to parallelize both matrix--vector products with OpenMP. We also store the original constraint matrix to evaluate the stopping criterion after reversing the transformations.
\subsection{Stopping criterion in the original coordinates}\label{sec:accuracy}
Whenever we check the stopping criterion, we evaluate the KKT conditions at the unrelaxed iterate $\hat z^k$ and the weighted average $\bar z_{k+1}$. In addition to the multipliers $y$ for the constraints on $Ax$, we use multipliers $\lambda$ for the bounds on $x$, with positive values corresponding to lower bounds and negative values to upper bounds. In the coordinates of the transformed LP, the optimality condition for the proximal step gives the following multipliers at the unrelaxed iterate
\begin{equation}\label{eq:raw-lambda}
 \hat\lambda=T^{-1}(\hat x-x)+c+A^\top\hat y.
\end{equation}
For the weighted average, we reconstruct $\bar\lambda$ from $\bar x,\bar y$ using
\begin{equation}\label{eq:avg-lambda}
 \bar\lambda=\bar s+T^{-1}\bigl[\Pi_X(\bar x-T\bar s)-\bar x\bigr],
 \qquad \bar s=c+A^\top\bar y.
\end{equation}
We then recover $(x,y,\lambda)$ in the original coordinates, including the eliminated rows and variables. We evaluate the residuals using the original LP data so that the stopping criterion is independent of the scaling used in the iteration.

With $b_j=\max(\{0\}\cup\{|t|:t\in\{\underline b_j,\overline b_j\}\cap\R\})$, define the primal and dual residuals by
\begin{align*}
 r_C&=Ax-\Pi_C(Ax),& r_X&=x-\Pi_X(x),\\
 r_y&=y-\Pi_Y(y),& r_\lambda&=\lambda-\Pi_{-\operatorname{dom}\delta_X^*}(\lambda),\\
 r_s&=c+A^\top y-\lambda.&&
\end{align*}
To compute complementarity, define $y'=\Pi_Y(y)$ and $\lambda'=\Pi_{-\operatorname{dom}\delta_X^*}(\lambda)$. Let $a$ and $d$ be the vectors of slacks and corresponding nonnegative multipliers, with entries for each finite bound as in the following table (equality rows are excluded).
\[
\begin{array}{c|cc}
 &a&d\\\hline
 \text{lower bound on }x_i&x_i-\ell_i&(\lambda_i')_+\\
 \text{upper bound on }x_i&u_i-x_i&(-\lambda_i')_+\\
 \text{lower bound on }(Ax)_j&(Ax)_j-\underline b_j&(-y_j')_+\\
 \text{upper bound on }(Ax)_j&\overline b_j-(Ax)_j&(y_j')_+
\end{array}
\]
Set
\begin{align*}
 e_p&=\max\left\{\frac{\sqrt{\|r_C\|_2^2+\|r_X\|_2^2}}{1+\|b\|_2},\|r_X\|_2\right\},\\
 e_d&=\frac{\sqrt{\|r_s\|_2^2+\|r_y\|_2^2+\|r_\lambda\|_2^2}}{1+\|c\|_2},\qquad
 e_c=\frac{\|a\odot d\|_2}{\max\{1,\|a\|_2\|d\|_2\}}.
\end{align*}
Let $c_0$ be the additive constant in the original objective written in minimization form. Define the primal objective and two dual objective estimates by
\begin{align*}
 P&=c^\top x+c_0,\\
 D_{\rm b}&=-g(y')-\delta_X^*(-\lambda')+c_0,\\
 D_{\rm h}&=-g(y')+x^\top\lambda+c_0,\\
 e_g^{\rm b}&=\frac{|P-D_{\rm b}|}{1+|P|+|D_{\rm b}|},\qquad
 e_g^{\rm h}=\frac{|P-D_{\rm h}|}{1+|P|+|D_{\rm h}|}.
\end{align*}
The first dual estimate uses the variable bounds and the second uses the inner product of the primal variables and their bound multipliers, as in HPR-LP \cite{hpr}. They agree when the bound multipliers have valid signs and complementarity holds at the variable bounds. We check both gaps, since the iterates need not satisfy complementarity. The stopping criterion is
\begin{equation}\label{eq:relative-kkt-residual}
 R_{\rm KKT}=\max\{e_p,e_d,e_c,e_g^{\rm b},e_g^{\rm h}\}.
\end{equation}
We stop when $R_{\rm KKT}<\varepsilon_{\rm KKT}$, where $\varepsilon_{\rm KKT}>0$ is the tolerance. Whether we meet this criterion or reach the time limit, we return the point with the smallest value of $R_{\rm KKT}$ found so far.

We normalize the primal and dual residuals as in HPR-LP \cite{hpr} and use the gap $e_g^{\rm h}$. Our stopping criterion also checks complementarity, whether $x$ satisfies its bounds, and the gap $e_g^{\rm b}$. In the experiments, we use each solver's own stopping criterion and report the termination status and residuals it computes.

\subsection{Choice of restart candidates}\label{sec:segment}
We consider points on the segment joining the unrelaxed iterate $\hat z^k$ and the weighted average $\bar z_{k+1}$. For example, if the endpoints lie on opposite sides of an equality constraint, some point on the segment satisfies it. We can check such points without another matrix--vector multiplication. For LPs in general form, we sample the segment on a fixed grid of six points
\[
 \Theta_k=\{0,0.2,0.4,0.6,0.8,1\}.
\]
For LPs in standard form ($X=\R_+^n$, $C=\{b\}$), both endpoints satisfy $x\geq0$, so the entire segment does as well. We therefore keep the endpoints and replace the interior grid points with an approximate minimizer of a convex function that measures the residual of the equality constraints, dual infeasibility and the duality gap. Let $(T_{\rm sel},E_{\rm sel})$ be the current matrices for the first $e_0$ accepted restarts and the reference matrices thereafter. For $z(t)=(1-t)(\hat x^k,\hat y^k)+t\bar z_{k+1}$, define
\begin{align*}
 \phi(x,y)&=\tfrac12\|Ax-b\|_{E_{\rm sel}}^2
    +\tfrac12\|(c+A^\top y)_-\|_{T_{\rm sel}}^2
    +\tfrac{\beta_g}{2}(c^\top x+b^\top y)^2,\\
 \beta_g&=\frac1{\max\{1,c^\top T_{\rm sel}c+b^\top E_{\rm sel}b\}}.
\end{align*}
The scalar function $t\mapsto\phi(z(t))$ is convex and continuously differentiable. We check the derivative at both endpoints. If the minimum lies in the interior, we use 28 bisection steps to locate a zero of the derivative. With $t_k$ denoting the resulting parameter, we take
\[
 \Theta_k=\{0,1,t_k\}.
\]
We use $\phi$ only to propose a candidate, which we compare with the endpoints using \eqref{eq:choose-restart}. The matrix--vector products needed to evaluate $\phi$ and its derivative are available from the endpoints.

\subsection{Updating \texorpdfstring{$\sigma$}{sigma}}\label{sec:sigma-implementation}
We update $\sigma$ at accepted restarts using $\widehat\sigma$ from \eqref{eq:sigma-target}. If $\|\Delta x\|_{T_0^{-1}}^2\le10^{-32}$ or $\|\Delta y\|_{E_0^{-1}}^2\le10^{-32}$, we leave $\sigma$ unchanged. Otherwise, let $m_k$ be the residual \eqref{eq:restart-merit}, $m_{\rm best}$ the smallest residual observed at a checkpoint so far, and $\sigma_{\rm best}$ the value of $\sigma$ at which this minimum was attained. Following HPR-LP \cite{hpr}, we compute the logarithm of a weighted geometric mean of $\widehat\sigma$ and $\sigma_{\rm best}$. The larger $m_k$ relative to $m_{\rm best}$, the more weight we give to $\sigma_{\rm best}$. Since residuals need not be comparable across metrics, we choose the weight heuristically and set
\[
 a=\exp(-0.05m_k/m_{\rm best}),\qquad
 q=a\log\widehat\sigma+(1-a)\log\sigma_{\rm best},
\]
where we set $a=1$ when $m_{\rm best}$ is zero or unavailable.

Near a solution, we also balance the relative primal and dual infeasibilities in the original model. For the accepted restart point, let $e_p,e_d,e_g^{\rm b}$ be the quantities defined in Section~\ref{sec:accuracy}. Set
\[
 h=\max\{\min(e_p,e_d),\min(e_g^{\rm b},m_k)\},\qquad
 \theta(h)=\begin{cases}
 0,&h>9\cdot10^{-10},\\
 1/2,&5\cdot10^{-10}<h\le9\cdot10^{-10},\\
 1,&h\le5\cdot10^{-10}.
 \end{cases}
\]
The correction applies only when at least one of the primal and dual infeasibility measures is at most $9\cdot10^{-10}$ and either $e_g^{\rm b}$ or $m_k$ does not exceed that threshold. For positive $e_p,e_d$, we clip $\theta(h)\log(e_d/e_p)$ to $[-\log100,\log100]$ and add it to $q$. We then update $\sigma$ as follows.
\begin{equation}\label{eq:sigma-update}
 \sigma^+=\exp\left[
 \Pi_{[\log\sigma_{\min},\log\sigma_{\max}]}
 \left(q+\Pi_{[-\log100,\log100]}\left(\theta(h)\log\frac{e_d}{e_p}\right)\right)\right].
\end{equation}
The correction is zero when $\theta=0$ or both infeasibilities vanish. When $\theta>0$, the correction after clipping is $+\log 100$ if $e_p=0<e_d$ and $-\log 100$ if $e_d=0<e_p$.

\subsection{Initialization and parameter values}
The fixed reference matrices are constructed from \eqref{eq:diag} with
\[
 \sigma=1,\qquad w_i=1,\qquad
 \omega_j=\frac1{\max\{1,\max_i|A_{ji}|\}}.
\]
Initially, $w=\omega=\mathbf1$, $y_0=0$ and $(x_0)_i=10^{-4}$, except that when both bounds are finite and $u_i\le10^{-4}$, we set $(x_0)_i=u_i/2$. Let
$\widehat b_j=\max\{|b|:b\in\{\underline b_j,\overline b_j\}\cap\R\}$,
assigning zero when there is no finite endpoint. The initial scale is
\[
 \sigma_0=\Pi_{[\sigma_{\min},\sigma_{\max}]}
 \left(\sqrt{\frac{\sum_j \frac{\widehat b_j^2}{\sum_i|A_{ji}|}}
 {\sum_i \frac{c_i^2}{\sum_j|A_{ji}|}}}\right)
\]
when both sums are positive and finite, and $\sigma_0=1$ otherwise. Table~\ref{tab:parameters} lists the parameter values used in the experiments. We update the column weights and the row weights at most 30 times each.
\begin{table}[!htbp]
\centering\small
\caption{Parameter values used in the experiments.}\label{tab:parameters}
\begin{tabular}{@{}ll@{}}
\toprule
Parameter & Value\\
\midrule
Spectral bound and relaxation & $\kappa=0.99$, $\epsilon=0.01$\\
Restart triggers & $(\alpha_s,\alpha_n,\alpha_\ell)=(0.2,0.6,0.2)$\\
Restart acceptance test & $e_0=10$, $\beta=0.8$, $L=5$\\
Restart limits & at least $20$ inner iterations, $e_{\max}=1000$\\
Checkpoint schedule & first inner iteration, then batches of $100$\\
Primal--dual scale $\sigma$ & bounds $[10^{-8},10^8]$, update \eqref{eq:sigma-update}\\
Column weights $w_i$ & $w_{\min}=10^{-3}$, $\alpha_w=0.7$, at most $30$ updates\\
Row weights $\omega_j$ & $\delta=0.1$, $\alpha_\omega=0.5$, $F_\omega=2$\\
Row weight limits & $\omega_j/\omega_j^0\in[0.1,10]$, at most $30$ updates\\
\bottomrule
\end{tabular}
\end{table}

\section{Computational experiments}\label{sec:exp}
\subsection{Experimental setup}
We compare PAPC-LP and the CPU implementation of HPR-LP on 59 LPs from Mittelmann's benchmark collection \cite{mittelmann}. We ran both solvers on an AMD EPYC 7H12 processor, using eight OpenMP threads bound to eight distinct physical cores (logical CPUs 0, 8, 16, 24, 32, 40, 48 and 56). We used a tolerance of $10^{-8}$ and a time limit of 1000 seconds for both solvers. We used C++ implementations of HPR-LP and PAPC-LP, compiled in Release mode with native CPU optimizations. The matrix with the most nonzero entries has approximately $3\cdot10^7$ rows, $3.3\cdot10^7$ columns and $9.3\cdot10^7$ nonzeros.

We relaxed all integrality constraints and gave both methods the same input LPs. PAPC-LP used the elementary preprocessing described in Section~\ref{sec:impl}. HPR-LP used its own preprocessing and scaling. We report the solver times, iteration counts and termination statuses from both solvers. Solver times exclude the time spent reading the MPS files. We also compare the available end-to-end timings.

\subsection{Results}
\begin{figure}[!htbp]
\centering\includegraphics[width=.83\linewidth]{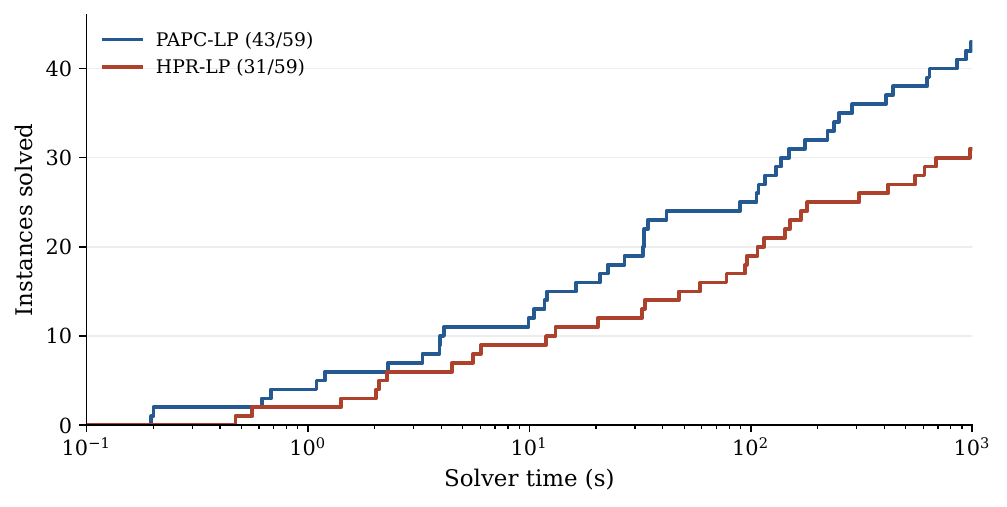}
\caption{Number of LPs solved as a function of solver time.}\label{fig:solved}
\end{figure}

Under their respective stopping criteria, PAPC-LP solves 43 of the 59 instances, including all 31 solved by HPR-LP. Neither method solves the remaining 15 instances. Table~\ref{tab:benchmark-summary} summarizes the results, and Figure~\ref{fig:solved} shows the number of instances solved within a given time.
\begin{table}[!htbp]
\centering
\caption{CPU results for all 59 instances. The last two rows count only instances solved by both methods.}\label{tab:benchmark-summary}
\begin{tabular}{@{}lrr@{}}\toprule
 & PAPC-LP & HPR-LP\\\midrule
Instances solved &43&31\\
Solve rate &74.1\%&53.4\%\\
Solved by both &\multicolumn{2}{c}{31}\\
Solved by only one &12&0\\
Solved by neither &\multicolumn{2}{c}{15}\\
Shorter solver time &27&4\\
Fewer iterations &27&4\\\bottomrule
\end{tabular}
\end{table}

Let $\mathcal B$ be the set of 31 instances solved by both methods. The geometric mean of the ratios of HPR-LP to PAPC-LP solver times is
\[
 \exp\left(\frac1{|\mathcal B|}\sum_{i\in\mathcal B}\log\frac{t_i^{\rm HPR}}{t_i^{\rm PAPC}}\right)=2.73,
\]
and the median ratio is approximately $2.80$. For iteration counts, the corresponding geometric mean is $2.29$. To include unsuccessful runs, define $\tilde t_i$ as the solver time for a successful run and 1000 seconds otherwise. The geometric mean of $(\tilde t_i^{\rm HPR}+10)/(\tilde t_i^{\rm PAPC}+10)$ over all 59 instances is $1.80$. For the 31 instances solved by both methods, the geometric mean of the ratios of HPR-LP to PAPC-LP wall times is $2.44$. Wall times include the time spent reading the MPS files and any other overhead the solvers measure. For HPR-LP, we use the sum of the reading and solve times.

\begin{table}[!htbp]
\centering\small
\caption{Selected instances illustrating the range of outcomes. Times are in seconds, as measured by each solver. TL indicates that the solver reached the time limit without solving the instance. The complete results are in Table~\ref{tab:mittelmann-results}.}\label{tab:selected}
\begin{tabular}{@{}lrrrr@{}}\toprule
 &\multicolumn{2}{c}{PAPC-LP}&\multicolumn{2}{c}{HPR-LP}\\
\cmidrule(lr){2-3}\cmidrule(l){4-5}
Instance & Time & Iterations & Time & Iterations\\\midrule
\texttt{Dual2\_5000}&438.08&2,211&TL&11,016\\
\texttt{L2CTA3D}&130.05&4,414&978.08&43,650\\
\texttt{Linf\_520c}&22.56&27,926&96.08&73,050\\
\texttt{cont1}&407.77&1,611,643&TL&719,918\\
\texttt{cont11}&TL&1,255,128&TL&660,958\\
\texttt{degme}&640.92&180,226&608.49&166,350\\
\texttt{fome13}&9.90&26,424&11.89&38,100\\
\texttt{pds-100}&26.89&13,121&33.14&17,700\\
\texttt{s250r10}&32.80&24,128&687.47&282,600\\
\texttt{thk\_63}&626.02&10,919&552.63&19,800\\\bottomrule
\end{tabular}
\end{table}

Table~\ref{tab:selected} illustrates the differences among instances. On \texttt{L2CTA3D} and \texttt{s250r10}, PAPC-LP takes considerably fewer iterations and less time than HPR-LP. HPR-LP is faster on \texttt{degme} and \texttt{thk\_63}, even though PAPC-LP takes fewer iterations on the latter. On \texttt{Dual2\_5000} and \texttt{cont1}, PAPC-LP reaches the tolerance of $10^{-8}$ while HPR-LP reaches the time limit. Neither method solves \texttt{cont11}.

The mean value of $r_k$ is close to two on every instance, ranging from $1.874$ to $1.990$. The results reflect the combined effects of relaxation, averaging, preconditioning, restarts and implementation choices.

\subsection{Sensitivity to the LP formulation}
Equivalent formulations of an LP can lead to very different step sizes. For example, PAPC-LP solves the original formulation of \texttt{Dual2\_5000} in 2,211 iterations. In a separate experiment, we used a presolved version of the same problem in which large bounds on the variables are transferred to bounds on the linear constraints. By iteration 1,008, the primal and dual infeasibilities are much smaller than the tolerance, but the gap remains $2.065\cdot10^{-8}$. After 68,511 iterations, it is still $2.021\cdot10^{-8}$. During this period, $\sigma$ remains at approximately $2.427\cdot10^6$, and no further restarts are accepted.

A change in the formulation can affect both the initialization of $\sigma$ and the relative magnitudes of the primal and dual residuals. It remains unclear how to adapt the metric when the gap decreases slowly despite small relative infeasibilities.
\section{Infeasibility detection}\label{sec:certificates}
We now consider the case $\Z=\varnothing$. Infeasibility detection for
PDHG has been studied in \cite{pdhginfeas}. We derive approximate certificates from \eqref{eq:one_step} without identifying which bounds are active.

Let $K_X=\operatorname{dom}\delta_X^*$. The theorems of the alternative
for polyhedra \cite[Corollaries~19.3.3 and~22.3.1]{rockafellar}
characterize infeasibility of the primal and dual LPs as follows. The primal LP is infeasible if and only if the set
\begin{equation}\label{eq:primal-certificate}
 \mathcal H=\{(h,s)\in Y\times K_X:
 s+A^\top h=0,\ \delta_X^*(s)+g(h)\le-1\}
\end{equation}
is nonempty. The dual LP is infeasible if and only if the set
\begin{equation}\label{eq:dual-certificate}
 \mathcal D=\{d\in\operatorname{rec}X:
 Ad\in\operatorname{rec}C,\ c^\top d\le-1\}
\end{equation}
is nonempty. If $\mathcal D\ne\varnothing$ and the primal LP is
feasible, then the primal LP is unbounded.

Consider Algorithm~\ref{alg:papc} with fixed step sizes $T$ and $E$.
We use the weighted average $\bar z_N$ and the difference $z^N-z^0$ to construct two candidates,
$(h_N,s_N)$ for primal infeasibility and $d_N$ for dual infeasibility. Set
\begin{equation}\label{eq:certificate-candidates}
 \Delta_N=\frac{z^N-z^0}{W_N},\qquad
 h_N=\bar y_N,\qquad
 s_N=-c-A^\top h_N-T^{-1}\Delta_{x,N},\qquad
 d_N=\bar x_N.
\end{equation}
To satisfy the inequalities with right-hand side $-1$ in
\eqref{eq:primal-certificate} and \eqref{eq:dual-certificate}, we rescale the candidates.
Define their margins by
\[
 \mu_{p,N}=-\delta_X^*(s_N)-g(h_N),\qquad
 \mu_{d,N}=-c^\top d_N.
\]
If a margin is positive, dividing the candidate by that margin makes the corresponding inequality hold with equality. Both margins are finite since $s_N\in K_X$, as shown in Appendix~\ref{app:certificates}.
When $\mu_N=\max\{\mu_{p,N},\mu_{d,N}\}>0$, select
$(h_N,s_N)/\mu_N$ if $\mu_{p,N}\ge\mu_{d,N}$ and $d_N/\mu_N$
otherwise.

\begin{theorem}[Approximate infeasibility certificates]
\label{thm:infeasibility}
Suppose $\Z=\varnothing$ and \eqref{eq:metric} holds. Under the iteration in Algorithm~\ref{alg:papc}, $\mu_N>0$ for all sufficiently large $N$. For such $N$,
\begin{align*}
 \dist\left(\frac{(h_N,s_N)}{\mu_N},\mathcal H\right)
 &=O(N^{-1}) &&\text{if }\mu_{p,N}\ge\mu_{d,N},\\
 \dist\left(\frac{d_N}{\mu_N},\mathcal D\right)
 &=O(N^{-1}) &&\text{otherwise}.
\end{align*}
In particular, if $\mu_{p,N}\ge\mu_{d,N}$, then $(h,s)=(h_N,s_N)/\mu_N$
satisfies $\|s+A^\top h\|=O(N^{-1})$. Otherwise, $d=d_N/\mu_N$ satisfies
$\dist(d,\operatorname{rec}X)+\dist(Ad,\operatorname{rec}C)=O(N^{-1})$.
If only the primal LP is infeasible, then $\mu_{p,N}\ge\mu_{d,N}$ for all sufficiently large $N$. If only the dual LP is infeasible, then $\mu_{d,N}>\mu_{p,N}$ for all sufficiently large $N$. If both are infeasible, either type of certificate may be selected.

The same result applies to Algorithm~\ref{alg:solver} run indefinitely
with the acceptance rule \eqref{eq:reference}. Only finitely many
restarts are accepted, and the rate holds in the final outer iteration,
with $N$ denoting its length.
\end{theorem}

Appendix~\ref{app:certificates} shows that $\mu_N$ eventually grows at least linearly in $N$ and that both residuals before normalization are $O(\mu_N/N)$. We compute both candidates from quantities already available in the iteration. At finite $N$, $\mu_N>0$ alone does not certify
infeasibility, since the normalized candidate may still violate the equality in
\eqref{eq:primal-certificate} or the recession cone conditions in \eqref{eq:dual-certificate}.
Certificate tests are not used in the computational experiments.

\section{Conclusion}
We showed how to choose the relaxation parameter at each iteration using the difference between the predictor and the corrector. The same analysis establishes convergence of the iterates and bounds the primal--dual gap of the weighted average over bounded sets. For LPs, polyhedral error bounds show that with fixed step sizes, the distance from the iterates to the solution set converges linearly to zero. For initial points in a bounded set, the distance from the weighted average to the solution set is bounded by a constant times the initial distance divided by the number of iterations.

We adjust the step sizes separately for each coordinate at restarts and measure the residual in a fixed metric to decide whether to accept a restart. PAPC-LP uses two sparse matrix--vector multiplications per inner iteration. In our experiments, PAPC-LP solved more instances than the CPU implementation of HPR-LP under their respective stopping criteria.

It remains to determine how much each component contributes to the performance of PAPC-LP and how the two methods compare under a common independent stopping test. The experiments also raise the question of how to make the step sizes less sensitive to the formulation of the LP.

\clearpage\appendix

\section{Further convergence results for fixed step sizes}\label{app:prox-gap}
\subsection{Proof of Corollary~\ref{cor:ergodic}}\label{app:proof-ergodic}
\begin{proof}
Sum \eqref{eq:one_step} over $k=0,\ldots,N-1$. The term $-r[(2-r)D+2Q]$ is nonpositive at each iteration under \eqref{eq:rule}, and also for $r_k=1$ by \eqref{eq:Cbound}. Dividing by $2W_N$ and using convexity of $\mathcal L(\cdot,y')$ and concavity of $\mathcal L(x',\cdot)$ yields
\[
 \mathcal L(\bar x_N,y')-\mathcal L(x',\bar y_N)
 \le\frac{\|z^0-z'\|_M^2-\|z^N-z'\|_M^2}{2W_N}.
\]
Since $r_k\ge1$, $W_N\ge N$, and the result follows.
\end{proof}

\subsection{Polyhedral error bound}\label{app:pwa-error}
Let $F$ be continuous and affine on each member of a finite cover by closed polyhedra, with $F^{-1}(0)\ne\varnothing$. The graph of its inverse is a finite union of polyhedra. Robinson's outer Lipschitz continuity theorem \cite{robinson1981}, in the form of \cite[Theorem~3D.1]{dontchev2009}, applied to $F^{-1}$ at zero, gives constants $\delta,H>0$ such that
\begin{equation}\label{eq:pwa-error}
 \|F(z)\|<\delta\quad\Longrightarrow\quad
 \dist(z,F^{-1}(0))\le H\|F(z)\|.
\end{equation}
The norms are arbitrary fixed finite-dimensional norms. The assertion holds for every point with sufficiently small residual, including points in an unbounded sequence. We use \eqref{eq:pwa-error} with $F=\mathcal P-I$ and $F=F_{\rm ref}$.

\subsection{Proof of Proposition~\ref{prop:linear}}\label{app:proof-linear}
\begin{proof}
For the LP~\eqref{eq:lp}, each of the three proximal maps is continuous and affine on each of finitely many closed polyhedra covering its domain. The same is true of their
composition and of $F=\mathcal P-I$. By the proof of Theorem~\ref{thm:fejer}, $F^{-1}(0)=\Z$.
Apply \eqref{eq:pwa-error} with the $M$-norm in both spaces. Since
$F(z^k)\to0$, there exist $k_0$ and $H_0<\infty$ with
\[
 \dist_M(z^k,\Z)\le H_0\norm{F(z^k)}{M}\qquad(k\ge k_0).
\]
For each $k<k_0$ with $F(z^k)\ne0$, the ratio
$\dist_M(z^k,\Z)/\norm{F(z^k)}{M}$ is finite. If $F(z^k)=0$, then $z^k\in\Z$ and $z^j=z^k$ for all $j\ge k$.
Increasing $H_0$ if necessary to cover these finitely many ratios therefore gives a constant $H$
valid along the entire trajectory. Enlarge it once more so that
$H^2>\gamma:=\epsilon(1-\kappa^2)/2$.

For each $k$, choose a point $z_k^\star\in\Z$ closest to $z^k$ in the $M$-norm. Such a point
exists because $\Z=\operatorname{Fix}\mathcal P$ is nonempty and closed. Applying
\eqref{eq:fejer} with $z^\star=z_k^\star$ gives
\begin{align*}
 \dist_M(z^{k+1},\Z)^2
 &\le\norm{z^{k+1}-z_k^\star}{M}^2\\
 &\le\dist_M(z^k,\Z)^2-\gamma\norm{F(z^k)}{M}^2\\
 &\le(1-\gamma/H^2)\dist_M(z^k,\Z)^2.
\end{align*}
Taking $\rho=\sqrt{1-\gamma/H^2}$ proves the result.
\end{proof}

\section{Averaging and relaxation}\label{app:local}

\subsection{Proof of Proposition~\ref{prop:localcancel}}
\label{app:proof-cancel}

\begin{proof}
Choose $z^\star\in\Z$ closest to $z^0$ in the $M$-norm,
and let $d=\dist_M(z^0,\Z)$. The case $d=0$ is immediate,
so assume $d>0$. By Fej\'er monotonicity,
$\|z^k-z^\star\|_M\leq d$.

Let $a=\|x^k-x^\star\|_{T^{-1}}$ and
$b=\|y^k-y^\star\|_{E^{-1}}$.
Nonexpansiveness of the proximal mappings and \eqref{eq:metric}
give
\begin{align*}
 \|v^k-x^\star\|_{T^{-1}}&\leq a+\kappa b,\\
 \|\hat y^k-y^\star\|_{E^{-1}}
 &\leq b+\kappa(a+\kappa b).
\end{align*}
Since $\kappa<1$ and $a^2+b^2\leq d^2$, it follows that
\[
 \|(v^k,\hat y^k)-z^\star\|_M\leq 3d.
\]
Taking the weighted average and applying the triangle inequality gives
$\|\bar z_N-z^0\|_M\leq4d$.

Let $\mathcal D=\operatorname{dom}f\times\operatorname{dom}g$.
If $z^0$ ranges over a bounded set, then $d$ is bounded. Since $\|\bar z_N-z^0\|_M\leq4d$, the weighted averages are also bounded. Choose bounded closed boxes $\mathcal U\subset\operatorname{int}\mathcal V$ such that $\mathcal U$ contains all such $\bar z_N$ and at least one saddle point. Define
\[
 G(z)=
 \max_{z'=(x',y')\in\mathcal V\cap\mathcal D}
 \{\Lagr(x,y')-\Lagr(x',y)\}.
\]
On $\mathcal U\cap\mathcal D$, the function $G$ is nonnegative, convex,
and piecewise affine. Indeed, the maximum can be taken
over the vertices of the finitely many polyhedra on which $f$
and $g$ are affine within $\mathcal V$.

Moreover, $G(z)=0$ on $\mathcal U\cap\mathcal D$ if and only if
$z\in\Z$. Suppose that $z\notin\Z$. Then there exists $z'=(x',y')\in\mathcal D$ such that $\Lagr(x,y')-\Lagr(x',y)>0$. By convexity and concavity of the Lagrangian, this inequality continues to hold if we replace $z'$ by any point on the segment from $z$ to $z'$ other than $z$. Since $z$ lies in the interior of $\mathcal V$, we can choose such a point in $\mathcal V$. Thus $G(z)>0$.

On $\mathcal U\cap\mathcal D$, $G$ is the maximum of finitely many affine functions. Its zero set in this polyhedron is the nonempty set $\Z\cap\mathcal U$. Hoffman's error bound for the corresponding linear inequalities therefore gives a constant $H>0$ such that
\[
 \dist_M(z,\Z)\leq H G(z),
 \qquad z\in\mathcal U\cap\mathcal D.
\]
Choose a constant $R>0$ satisfying
$R\geq\operatorname{diam}_M(\mathcal V)$ and $R\geq4d$
uniformly over the bounded set of initial points.

Applying \eqref{eq:ergodic} directly at $z'$ gives the upper bound
$\|z^0-z'\|_M^2/(2W_N)$, which need not vanish with $d$. We therefore test at a point on the
segment from $\bar z_N$ to $z'$.
For any $z'\in\mathcal V\cap\mathcal D$, set
\[
 t=\frac{4d}{R},
 \qquad \tilde z=(1-t)\bar z_N+tz'.
\]
Then $\|\tilde z-z^0\|_M\leq8d$. Applying \eqref{eq:ergodic}
to $\tilde z=(\tilde x,\tilde y)$ yields
\begin{align*}
 t[\Lagr(\bar x_N,y')-\Lagr(x',\bar y_N)]
 &\leq\Lagr(\bar x_N,\tilde y)-\Lagr(\tilde x,\bar y_N)\\
 &\leq\frac{32d^2}{W_N}.
\end{align*}
Taking the maximum over $z'$, we obtain $G(\bar z_N)\leq8Rd/W_N$.
Hence \eqref{eq:localavg} holds with $C_{\mathrm{av}}=8HR$.
\end{proof}

\subsection{Analysis of the scalar example}

The relaxed iteration corresponding to \eqref{eq:localpc}
has the matrix
\[
 \begin{pmatrix}
 1-rs^2&-rs(1-s^2)\\
 rs&1-rs^2
 \end{pmatrix}.
\]
Introducing the complex coordinate
\[
 w^k=x^k+i\sqrt{1-s^2}\,y^k
\]
gives $w^{k+1}=\lambda_+(r_k)w^k$, with $\lambda_+$ defined
in \eqref{eq:modal}.

Since $\hat x-x=-s\hat y$ and $\hat y-y=sv$, summing the
relaxed updates yields
\[
 z^N-z^0=sW_N(-\bar y_N,\bar x_N),
\]
which proves \eqref{eq:telescoping}.

Also, $\hat x-v=-sd_y$ and $x-v+sd_y=-d_x$, so that
$Q=sd_xd_y$. Thus $2|Q|\leq sD$, and \eqref{eq:rule}
implies \eqref{eq:nearreflect}.

As $s\to0$, uniformly over $r\in[1,2]$,
\[
 \log\lambda_+(r)=irs+O(s^2).
\]
Since $w^0=1$ and $N_s=O(1/s)$, we obtain
\[
 w^{N_s}
 =\exp\bigl(isW_{N_s}+O(s)\bigr).
\]
For adaptive relaxation, \eqref{eq:nearreflect} gives
$sW_{N_s}=2\pi+O(s)$. Consequently,
$w^{N_s}=1+O(s)$ and $\|z^{N_s}-z^0\|_2=O(s)$.
Equation~\eqref{eq:telescoping} then gives
$\|\bar z_{N_s}\|_2=O(s)$.

For $r_k=1$, we instead have
\[
 sW_{N_s}=sN_s\to\frac{2\pi}{2-\epsilon},
 \qquad
 w^{N_s}\to\exp\left(\frac{2\pi i}{2-\epsilon}\right).
\]
Substituting these limits into \eqref{eq:telescoping} gives the limit of $\|\bar z_{N_s}^{(1)}\|_2$.

\section{Convergence with changing metrics and restarts}\label{app:restarts}
Inequality \eqref{eq:metric-bound} follows from \cite[Lemma~5.5]{chambollepock2016}.

\subsection{Uniform bounds for restart candidates}\label{app:output-lipschitz}
For any saddle point $z^\star$, nonexpansiveness of the proximal maps
and \eqref{eq:metric} give, with
$a=\norm{x-x^\star}{T^{-1}}$ and
$b=\norm{y-y^\star}{E^{-1}}$,
\begin{align*}
 \norm{v-x^\star}{T^{-1}}&\le a+\kappa b,\\
 \norm{\hat y-y^\star}{E^{-1}}&\le\kappa a+(1+\kappa^2)b,\\
 \norm{\hat x-x^\star}{T^{-1}}&\le(1+\kappa^2)a+
                                     \kappa(1+\kappa^2)b.
\end{align*}
The coefficient matrices for the two pairs $(v,\hat y)$ and
$\mathcal P(z)=(\hat x,\hat y)$ each have row and column sums bounded
by $L_\kappa=(1+\kappa)(1+\kappa^2)$. Their Euclidean operator norms
are therefore at most $L_\kappa$. Hence
\begin{equation}\label{eq:output-L-app}
 \norm{(v,\hat y)-z^\star}{M}\le L_\kappa\norm{z-z^\star}{M},\qquad
 \norm{\mathcal P(z)-z^\star}{M}\le L_\kappa\norm{z-z^\star}{M}.
\end{equation}
The sequence of inner iterates is Fej\'er monotone in the fixed metric of the outer iteration.
It follows that every average of the pairs $(v^k,\hat y^k)$ with positive weights, every $\hat z^k$, and every convex combination of
these points lies within $L_\kappa\norm{z_e-z^\star}{M_e}$ of the
same saddle point $z^\star$ in the $M_e$-norm.

\subsection{Proof of Theorem~\ref{prop:restarts}}\label{app:proof-restarts}
\begin{proof}
If only finitely many restarts are accepted, the metric is fixed in the final outer iteration. By Theorem~\ref{thm:fejer}, $z^k\to z^\star$ for some $z^\star\in\Z$. By continuity of the proximal mappings, $(v^k,\hat y^k)\to z^\star$ and $\hat z^k\to z^\star$. Since $1\le r_k\le2-\epsilon$, we also have $\bar z_{k+1}\to z^\star$.

Suppose that infinitely many restarts are accepted. Define
\[
 a_e=R_{\rm ref}(z_e),\qquad
 b_e=\max_{\max(0,e-L+1)\le j\le e}a_j.
\]
For all sufficiently large $e$, \eqref{eq:reference} gives $a_{e+1}\le\beta b_e$, hence $b_{e+1}\le b_e$. Each of $a_{e+1},\ldots,a_{e+L}$ is therefore at most $\beta b_e$, so $b_{e+L}\le\beta b_e$. Since $0\le a_e\le b_e$, we have $\sum_e a_e<\infty$.

$F_{\rm ref}$ is continuous and piecewise affine with finitely many pieces. Its zero set is $\Z$. By \eqref{eq:pwa-error}, $d_e:=\dist(z_e,\Z)\le H a_e$ for all sufficiently large $e$, and therefore $\sum_e d_e<\infty$.

To prove convergence to a single saddle point, we bound the distance
between $z_e$ and $z_{e+1}$ in terms of $d_e$.
Choose $z_e^\star\in\Z$ closest to $z_e$ in Euclidean distance and let $K=\sqrt{\overline m/\underline m}$. Fej\'er monotonicity within outer iteration $e$ and the uniform bounds on the eigenvalues of $M_e$ give
\[
 \|z-z_e^\star\|_2\le Kd_e
\]
for every inner iterate $z$. By \eqref{eq:output-L-app},
\[
 \|z_{e+1}-z_e\|_2
 \le\|z_{e+1}-z_e^\star\|_2+d_e
 \le(L_\kappa K+1)d_e.
\]
Thus $\{z_e\}$ is a Cauchy sequence. It converges to some $z^\infty\in\Z$, because $d_e\to0$ and $\Z$ is closed. Uniformly over inner iterates in outer iteration $e$,
\[
 \|z-z^\infty\|_2\le(K+1)d_e+\|z_e-z^\infty\|_2\longrightarrow0.
\]
By \eqref{eq:output-L-app}, $\hat z^k$ and $\bar z_{k+1}$ also converge to $z^\infty$.
\end{proof}

\section{Proof of Theorem~\ref{thm:infeasibility}}\label{app:certificates}
\begin{proof}
In the proof of Corollary~\ref{cor:ergodic}, the bound holds for every
$z'=(x',y')\in X\times Y$, even when $\Z=\varnothing$. Substituting
$z^N=z^0+W_N\Delta_N$ into $-\|z^N-z'\|_M^2/(2W_N)$ and expanding gives
\[
 \Lagr(d_N,y')-\Lagr(x',h_N)
 \le \langle M\Delta_N,z'-z^0\rangle
      -\frac{W_N}{2}\|\Delta_N\|_M^2.
\]
Subtract $\langle M\Delta_N,z'\rangle$ and take the supremum over
$x'\in X$ and $y'\in Y$ independently. Since $g^*=\delta_C$, we obtain
\[
 c^\top d_N+g(h_N)+\delta_X^*(s_N)
 +\delta_C(Ad_N-E^{-1}\Delta_{y,N})
 \le -\langle M\Delta_N,z^0\rangle
      -\frac{W_N}{2}\|\Delta_N\|_M^2.
\]
In particular, $s_N\in K_X$, $Ad_N-E^{-1}\Delta_{y,N}\in C$, and
\begin{equation}\label{eq:certificate-margin}
 \mu_{p,N}+\mu_{d,N}
 \ge \frac{W_N}{2}\|\Delta_N\|_M^2
       +\langle M\Delta_N,z^0\rangle.
\end{equation}

For the quadratic term in \eqref{eq:certificate-margin} to dominate
the linear term, it suffices to bound $\|\Delta_N\|_M$ away from zero.
The sets $AX-C$ and $c+A^\top Y+K_X$ are closed polyhedra.
Primal and dual feasibility are equivalent, respectively, to these
sets containing zero. Since $\Z=\varnothing$, LP duality implies that at least
one of them does not contain zero. Moreover,
\[
 E^{-1}\Delta_{y,N}\in AX-C,\qquad
 -T^{-1}\Delta_{x,N}\in c+A^\top Y+K_X.
\]
Consequently there is a constant $\gamma>0$ such that
$\|\Delta_N\|_M\ge\gamma$ for all $N$. By
\eqref{eq:certificate-margin} and Cauchy--Schwarz,
\[
 \mu_N\ge\frac{W_N}{4}\|\Delta_N\|_M^2
      -\frac12\|z^0\|_M\|\Delta_N\|_M
 \ge\frac{W_N}{8}\|\Delta_N\|_M^2>0
\]
for all sufficiently large $N$, as $W_N\ge N$.

Define the certificate residuals
\[
 R_p(h,s)=\|s+A^\top h\|,\qquad
 R_d(d)=\dist(d,\operatorname{rec}X)
          +\dist(Ad,\operatorname{rec}C).
\]
By \eqref{eq:certificate-candidates},
$R_p(h_N,s_N)=\|c+T^{-1}\Delta_{x,N}\|$.
The distance from a point in a box to the recession cone of the box
is bounded uniformly over the box. Since $d_N\in X$ and
$Ad_N-E^{-1}\Delta_{y,N}\in C$, it follows that, for a constant $B$
independent of $N$,
\[
 R_p(h_N,s_N)+R_d(d_N)\le B(1+\|\Delta_N\|_M).
\]
If $\mu_{p,N}\ge\mu_{d,N}$, let $(h,s)=(h_N,s_N)/\mu_N$. Then $(h,s)\in Y\times K_X$ and $\delta_X^*(s)+g(h)=-1$.
Otherwise, let $d=d_N/\mu_N$, so $c^\top d=-1$.
By positive homogeneity, $R_p(h,s)=R_p(h_N,s_N)/\mu_N$ in the first case and $R_d(d)=R_d(d_N)/\mu_N$ in the second. In either case the residual is at most
\[
 \frac{B(1+\|\Delta_N\|_M)}{\mu_N}
 \le \frac{8B}{W_N}(\gamma^{-2}+\gamma^{-1})
 =O(N^{-1}).
\]

We next show that for all sufficiently large $N$, the method can select $(h,s)$ only if the primal LP is infeasible and $d$ only if the dual LP is infeasible. Suppose first that $x^{\rm f}\in X$ is primal feasible, so $Ax^{\rm f}\in C$. For a candidate $(h,s)\in Y\times K_X$
with $\delta_X^*(s)+g(h)=-1$, the definition of the support function gives
\[
 -1=\delta_X^*(s)+g(h)\ge
 \langle x^{\rm f},s+A^\top h\rangle.
\]
It follows that $1\le\|x^{\rm f}\|R_p(h,s)$, so for sufficiently large $N$
the method cannot select a candidate for primal infeasibility.
Similarly, if the dual is feasible, choose
$y^{\rm f}\in Y$ and $s^{\rm f}\in K_X$ with
$c+A^\top y^{\rm f}+s^{\rm f}=0$. Since $s^{\rm f}$ and $y^{\rm f}$
have nonpositive inner products with the respective recession cones,
any $d$ with $-c^\top d=1$ satisfies
\[
 1=-c^\top d
 \le \|s^{\rm f}\|\dist(d,\operatorname{rec}X)
     +\|y^{\rm f}\|\dist(Ad,\operatorname{rec}C).
\]
Thus if the dual is feasible, the method eventually stops selecting $d$.

For sufficiently large $N$, if the method selects $(h,s)$, then $\mathcal H$ is nonempty and $(h,s)$ satisfies all its constraints except possibly $s+A^\top h=0$. By Hoffman's error bound \cite{hoffman}, $\dist((h,s),\mathcal H)$ is at most a constant times $R_p(h,s)$. If the method selects $d$, then $\mathcal D$ is nonempty and $c^\top d=-1$. Applying the same result to $\mathcal D$ bounds $\dist(d,\mathcal D)$ by a constant times $R_d(d)$, the sum of the distances of $d$ to $\operatorname{rec}X$ and $Ad$ to $\operatorname{rec}C$.
This proves the two $O(N^{-1})$ distance bounds.

Finally, for the restarted method, $F_{\rm ref}$ is piecewise affine
on finitely many closed polyhedra. Its range is therefore a finite
union of closed polyhedra and is closed. Since
$F_{\rm ref}^{-1}(0)=\Z=\varnothing$, we have
$\inf_z R_{\rm ref}(z)>0$. Infinitely many accepted restarts would
force $R_{\rm ref}(z_e)\to0$ by the bound $b_{e+L}\le\beta b_e$
derived from \eqref{eq:reference} in the proof of Theorem~\ref{prop:restarts}.
Thus only finitely many restarts are accepted. The metric stays fixed
in the final outer iteration, so the bounds proved above hold with $N$
counted from the start of that iteration.
\end{proof}

\clearpage
\section{Additional illustrations of averaging}\label{app:illustrations}
\begin{figure}[!htbp]
 \centering\includegraphics[width=.92\linewidth]{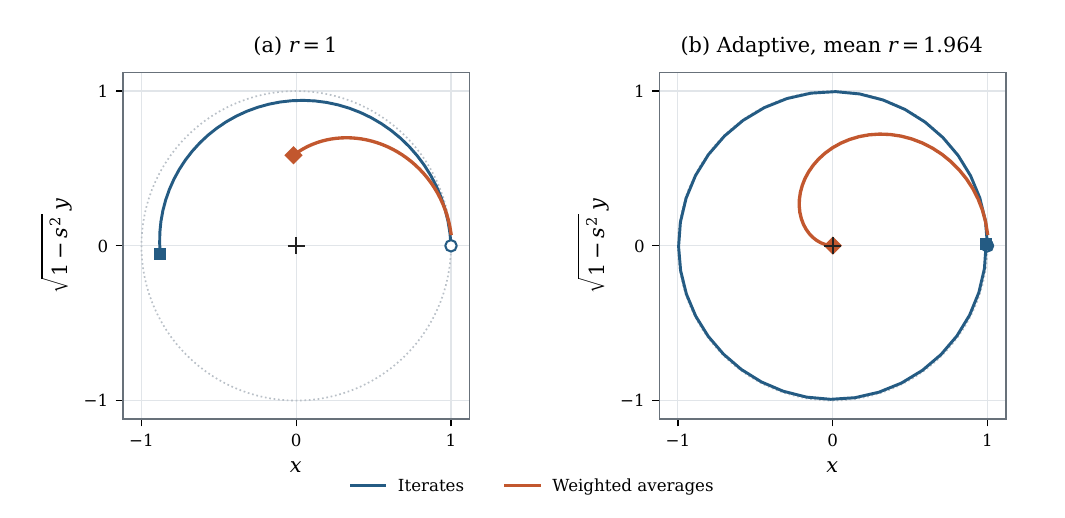}
 \caption{Scalar equality-constrained LP, $s=0.08$, $N=40$. Left: $r=1$. Right: adaptive relaxation. Markers indicate the initial point, last iterate, final weighted average and saddle point. In the right panel, the initial and final iterates nearly coincide, as do the final average and saddle point.}\label{fig:phase}
\end{figure}

\begin{figure}[!htbp]
 \centering\includegraphics[width=.85\linewidth]{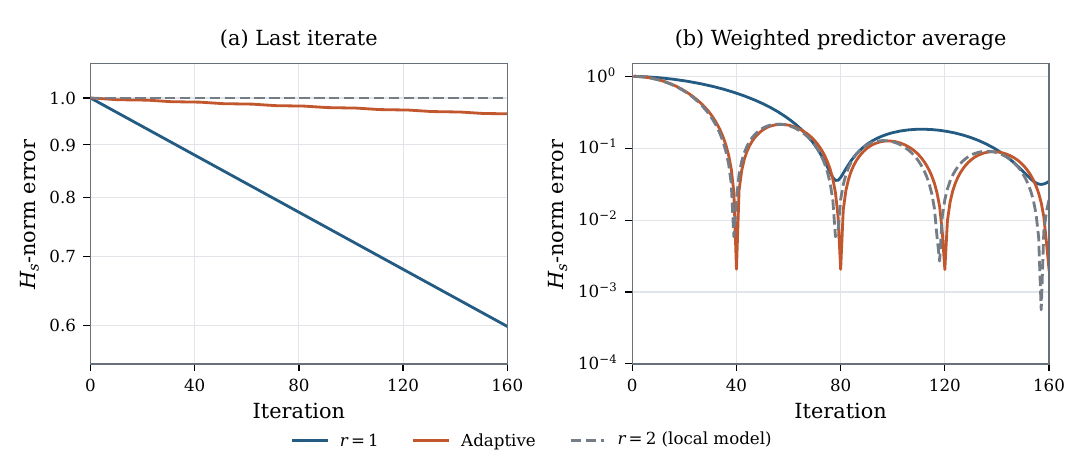}
 \caption{Errors in the $H_s$-norm for the last iterate and the weighted average as functions of the iteration count in the same scalar example. For comparison, we include $r=2$, which lies outside the range covered by Theorem~\ref{thm:fejer}.}\label{fig:errors}
\end{figure}

For the scalar LP in Section~\ref{sec:local}, take $s=0.08$, $z^0=(1,0)$ and $N=40$. With adaptive relaxation, the iterates complete approximately one oscillation in these 40 iterations. Figure~\ref{fig:phase} shows the resulting iterates in coordinates $(x,\sqrt{1-s^2}y)$. Let $H_s=\diag(1,1-s^2)$ for the corresponding metric. With $r=1$, the errors in the $H_s$-norm are $0.8795$ for the last iterate and $0.5852$ for the weighted average. With adaptive relaxation and $\epsilon=0.01$, the mean value of $r_k$ is $1.9643$ and the corresponding errors are $0.9912$ and $0.002072$. We chose this iteration count to illustrate cancellation in the weighted average. Figure~\ref{fig:errors} shows how the two errors vary with the iteration count.
For an example with a bound, consider $\min\{x_2:sx_1=0,\ x_2\ge0,\ x_1\in\R\}$ with the same $s$, initial state $(1,0.65,0)$, unit step sizes and $\epsilon=0.01$. The second coordinate is zero in both the predictor and the corrector. The relaxed iterate satisfies $x_2^{k+1}=(1-r_k)x_2^k$. The weighted average therefore satisfies the bound at every iteration. The second coordinate also contributes to $D$ and thus affects the choice of $r_k$.
\begin{figure}[!htbp]
 \centering\includegraphics[width=.75\linewidth]{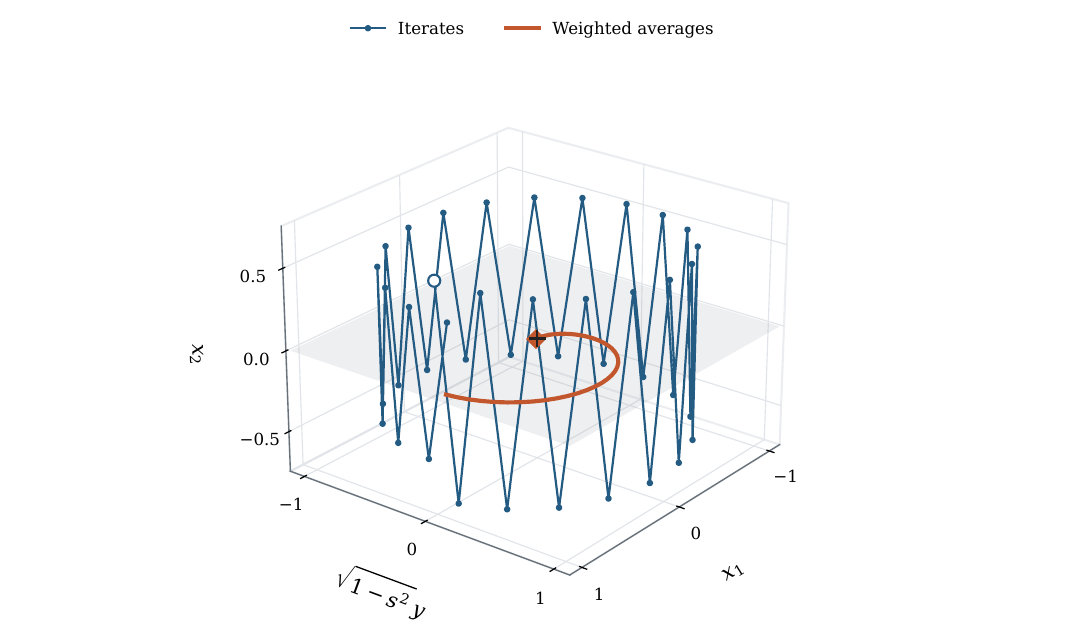}
 \caption{Example with the active bound $x_2=0$, using $N=40$ adaptive iterations. Every weighted average lies in the plane $x_2=0$.}\label{fig:3d}
\end{figure}

\clearpage
\begin{landscape}
\section{Complete computational results}\label{app:results}
The dimensions are those of the original MPS files, rounded to the nearest thousand.
The PAPC-LP residual is defined in \eqref{eq:relative-kkt-residual}.
For HPR-LP, we take the maximum of the primal residual, dual residual
and gap computed by the solver. Solver times may slightly exceed
the time limit because the solvers test for termination at checkpoints.
We used a tolerance of $10^{-8}$ and a time limit of 1000 seconds for all instances.

\begingroup
\small
\setlength{\tabcolsep}{5pt}
\renewcommand{\arraystretch}{1.00}
\setlength{\LTcapwidth}{\linewidth}
\setlength{\LTpre}{3pt}
\setlength{\LTpost}{0pt}
\begin{longtable}{@{}lrrrrrrrrrl@{}}
\caption{Results for all 59 LPs. PAPC and HPR denote PAPC-LP and HPR-LP,
respectively. \emph{P only} indicates that only PAPC-LP solved the instance.}
\label{tab:mittelmann-results}\\
\toprule
& \multicolumn{3}{c}{Original dimensions ($10^3$)}
& \multicolumn{2}{c}{Time (s)}
& \multicolumn{2}{c}{Iterations}
& \multicolumn{2}{c}{Residual} & \\
\cmidrule(lr){2-4}\cmidrule(lr){5-6}\cmidrule(lr){7-8}\cmidrule(lr){9-10}
Instance & Rows & Cols. & Nonzeros & PAPC & HPR & PAPC & HPR & PAPC & HPR & Status\\
\midrule
\endfirsthead
\multicolumn{11}{c}{\tablename\ \thetable{} -- continued}\\
\toprule
& \multicolumn{3}{c}{Original dimensions ($10^3$)}
& \multicolumn{2}{c}{Time (s)}
& \multicolumn{2}{c}{Iterations}
& \multicolumn{2}{c}{Residual} & \\
\cmidrule(lr){2-4}\cmidrule(lr){5-6}\cmidrule(lr){7-8}\cmidrule(lr){9-10}
Instance & Rows & Cols. & Nonzeros & PAPC & HPR & PAPC & HPR & PAPC & HPR & Status\\
\midrule
\endhead
\midrule
\multicolumn{11}{r}{Continued on next page}\\
\endfoot
\bottomrule
\endlastfoot
\texttt{Dual2\_5000} & 30001 & 33051 & 93002 & 438.08 & 989.50 & 2211 & 11016 & $4.06\cdot10^{-9}$ & $5.53\cdot10^{-7}$ & P only\\
\texttt{L1\_sixm1000obs} & 3083 & 1426 & 14263 & 115.99 & 179.68 & 10918 & 22050 & $9.21\cdot10^{-9}$ & $3.45\cdot10^{-9}$ & both\\
\texttt{L1\_sixm250obs} & 986 & 428 & 4280 & 20.86 & 32.22 & 6816 & 12600 & $8.82\cdot10^{-9}$ & $9.92\cdot10^{-9}$ & both\\
\texttt{L2CTA3D} & 210 & 10000 & 30000 & 130.05 & 978.08 & 4414 & 43650 & $8.42\cdot10^{-9}$ & $9.80\cdot10^{-9}$ & both\\
\texttt{Linf\_520c} & 93 & 69 & 566 & 22.56 & 96.08 & 27926 & 73050 & $4.02\cdot10^{-9}$ & $2.38\cdot10^{-9}$ & both\\
\texttt{Primal2\_1000} & 1299 & 2559 & 5498 & 1000.03 & 999.38 & 147133 & 227472 & $2.40\cdot10^{-7}$ & $2.61\cdot10^{-5}$ & neither\\
\texttt{a2864} & 22 & 201 & 20079 & 16.24 & 94.40 & 2311 & 11250 & $9.66\cdot10^{-9}$ & $7.83\cdot10^{-9}$ & both\\
\texttt{bdry2} & 377 & 251 & 1500 & 1000.01 & 999.88 & 1128641 & 1014848 & $5.24\cdot10^{-4}$ & $3.81\cdot10^{-3}$ & neither\\
\texttt{buildingenergy\_to\_lp} & 278 & 155 & 789 & 12.04 & 47.21 & 16623 & 44850 & $8.95\cdot10^{-9}$ & $7.55\cdot10^{-9}$ & both\\
\texttt{chromaticindex1024-7} & 68 & 74 & 270 & 0.62 & 0.47 & 606 & 570 & $3.44\cdot10^{-9}$ & $6.39\cdot10^{-9}$ & both\\
\texttt{cont1} & 161 & 40 & 400 & 407.77 & 999.97 & 1611643 & 719918 & $8.27\cdot10^{-9}$ & $3.62\cdot10^{-6}$ & P only\\
\texttt{cont11} & 161 & 80 & 400 & 1000.00 & 999.96 & 1255128 & 660958 & $2.72\cdot10^{-7}$ & $4.87\cdot10^{-3}$ & neither\\
\texttt{datt256\_lp} & 11 & 262 & 1504 & 1.09 & 5.57 & 505 & 2200 & $4.22\cdot10^{-9}$ & $8.95\cdot10^{-9}$ & both\\
\texttt{degme} & 186 & 659 & 8128 & 640.92 & 608.49 & 180226 & 166350 & $6.38\cdot10^{-9}$ & $9.83\cdot10^{-9}$ & both\\
\texttt{dlr1} & 1735 & 9143 & 18365 & 1000.50 & 998.11 & 46327 & 54681 & $1.40\cdot10^{-1}$ & $3.62\cdot10^{-1}$ & neither\\
\texttt{dlr2} & 7133 & 38868 & 78092 & 1006.61 & 991.54 & 10117 & 12458 & $1.75\cdot10^{-1}$ & $4.15\cdot10^{1}$ & neither\\
\texttt{ds-big\_to\_lp} & 1 & 175 & 4623 & 1000.06 & 999.73 & 613937 & 104159 & $9.02\cdot10^{-8}$ & $4.56\cdot10^{-2}$ & neither\\
\texttt{ex10} & 70 & 18 & 1162 & 0.68 & 2.09 & 606 & 1300 & $6.34\cdot10^{-9}$ & $4.58\cdot10^{-9}$ & both\\
\texttt{fhnw-binschedule0\_lp} & 58 & 319 & 1383 & 149.22 & 999.90 & 115229 & 704094 & $8.63\cdot10^{-9}$ & $1.00\cdot10^{0}$ & P only\\
\texttt{fhnw-binschedule1} & 773 & 1142 & 8611 & 1000.53 & 999.29 & 160123 & 136411 & $1.68\cdot10^{-5}$ & $1.23\cdot10^{-4}$ & neither\\
\texttt{fome13} & 49 & 98 & 285 & 9.90 & 11.89 & 26424 & 38100 & $9.95\cdot10^{-9}$ & $8.70\cdot10^{-9}$ & both\\
\texttt{graph40-40\_lp} & 361 & 103 & 1261 & 1.19 & 2.03 & 606 & 970 & $8.03\cdot10^{-9}$ & $9.02\cdot10^{-9}$ & both\\
\texttt{irish-electricity} & 104 & 62 & 523 & 1000.02 & 999.96 & 2316722 & 601299 & $3.07\cdot10^{-2}$ & $6.15\cdot10^{0}$ & neither\\
\texttt{karted} & 47 & 133 & 1770 & 105.96 & 142.96 & 103029 & 117300 & $8.54\cdot10^{-9}$ & $7.82\cdot10^{-9}$ & both\\
\texttt{neos-3025225\_lp} & 92 & 70 & 9358 & 32.48 & 114.69 & 12820 & 19800 & $9.06\cdot10^{-9}$ & $6.75\cdot10^{-9}$ & both\\
\texttt{neos-5052403-cygnet} & 38 & 33 & 4898 & 33.02 & 168.11 & 18920 & 76350 & $9.49\cdot10^{-9}$ & $9.04\cdot10^{-9}$ & both\\
\texttt{neos-5251015\_lp} & 487 & 137 & 1955 & 3.96 & 20.36 & 1208 & 4900 & $9.27\cdot10^{-9}$ & $2.57\cdot10^{-10}$ & both\\
\texttt{neos} & 479 & 37 & 1048 & 221.80 & 417.16 & 183734 & 358350 & $9.35\cdot10^{-9}$ & $8.97\cdot10^{-9}$ & both\\
\texttt{neos3} & 512 & 7 & 1543 & 2.30 & 2.28 & 1409 & 2200 & $9.85\cdot10^{-9}$ & $8.19\cdot10^{-9}$ & both\\
\texttt{ns1687037} & 51 & 44 & 1407 & 1000.01 & 999.93 & 1523641 & 446935 & $3.12\cdot10^{-3}$ & $1.00\cdot10^{0}$ & neither\\
\texttt{ns1688926} & 33 & 17 & 1712 & 1000.00 & 999.91 & 2189829 & 955462 & $2.05\cdot10^{-1}$ & $6.02\cdot10^{-4}$ & neither\\
\texttt{nug08-3rd} & 20 & 20 & 139 & 0.20 & 0.56 & 1008 & 1700 & $2.74\cdot10^{-9}$ & $5.99\cdot10^{-9}$ & both\\
\texttt{pds-100} & 156 & 505 & 1087 & 26.89 & 33.14 & 13121 & 17700 & $2.41\cdot10^{-9}$ & $6.59\cdot10^{-9}$ & both\\
\texttt{physiciansched3-3} & 266 & 80 & 1062 & 1000.05 & 999.92 & 687820 & 441996 & $5.00\cdot10^{-1}$ & $1.19\cdot10^{1}$ & neither\\
\texttt{qap15} & 6 & 22 & 95 & 3.92 & 13.10 & 16920 & 46800 & $9.49\cdot10^{-9}$ & $8.98\cdot10^{-9}$ & both\\
\texttt{rail02\_to\_lp} & 96 & 271 & 756 & 137.18 & 999.92 & 154236 & 540006 & $5.28\cdot10^{-9}$ & $3.01\cdot10^{-5}$ & P only\\
\texttt{rail4284} & 4 & 1093 & 11280 & 287.09 & 999.12 & 50324 & 147467 & $9.89\cdot10^{-9}$ & $2.42\cdot10^{-6}$ & P only\\
\texttt{rmine15\_lp} & 358 & 42 & 880 & 11.71 & 59.16 & 17421 & 51000 & $9.58\cdot10^{-9}$ & $9.97\cdot10^{-9}$ & both\\
\texttt{s100} & 15 & 364 & 1778 & 175.58 & 999.86 & 113939 & 262710 & $7.38\cdot10^{-9}$ & $7.61\cdot10^{-4}$ & P only\\
\texttt{s250r10} & 11 & 273 & 1319 & 32.80 & 687.47 & 24128 & 282600 & $4.78\cdot10^{-9}$ & $3.31\cdot10^{-9}$ & both\\
\texttt{s82\_lp} & 88 & 1691 & 7023 & 1000.21 & 999.38 & 169744 & 112777 & $1.50\cdot10^{-6}$ & $1.27\cdot10^{-1}$ & neither\\
\texttt{savsched1} & 296 & 329 & 1771 & 4.11 & 4.48 & 1309 & 990 & $6.80\cdot10^{-9}$ & $5.69\cdot10^{-9}$ & both\\
\texttt{scpm1\_lp} & 5 & 500 & 6250 & 89.21 & 999.49 & 22420 & 270210 & $9.46\cdot10^{-9}$ & $1.48\cdot10^{-7}$ & P only\\
\texttt{self} & 1 & 7 & 1149 & 0.20 & 1.41 & 505 & 1100 & $6.42\cdot10^{-17}$ & $3.19\cdot10^{-10}$ & both\\
\texttt{set-cover-model} & 10 & 1102 & 20442 & 1000.79 & 997.81 & 79425 & 87662 & $3.22\cdot10^{-8}$ & $6.93\cdot10^{-6}$ & neither\\
\texttt{shs1023\_to\_lp} & 134 & 445 & 1045 & 985.65 & 999.90 & 682031 & 634733 & $9.67\cdot10^{-9}$ & $5.75\cdot10^{-8}$ & P only\\
\texttt{square41} & 40 & 62 & 13566 & 249.39 & 999.24 & 67527 & 83403 & $7.65\cdot10^{-9}$ & $7.38\cdot10^{-4}$ & P only\\
\texttt{stat96v1} & 6 & 197 & 589 & 238.15 & 999.96 & 671749 & 1877363 & $7.52\cdot10^{-9}$ & $2.46\cdot10^{-7}$ & P only\\
\texttt{stat96v2} & 29 & 957 & 2852 & 1000.03 & 999.77 & 819950 & 937370 & $5.43\cdot10^{-8}$ & $4.13\cdot10^{-6}$ & neither\\
\texttt{stormG2\_1000} & 528 & 1259 & 3342 & 41.63 & 77.73 & 12919 & 49650 & $3.49\cdot10^{-9}$ & $6.87\cdot10^{-9}$ & both\\
\texttt{stp3d\_to\_lp} & 159 & 205 & 662 & 34.24 & 308.02 & 25123 & 156450 & $3.22\cdot10^{-9}$ & $9.85\cdot10^{-9}$ & both\\
\texttt{supportcase10\_to\_lp} & 166 & 15 & 555 & 10.48 & 107.29 & 17620 & 69600 & $9.15\cdot10^{-9}$ & $9.84\cdot10^{-9}$ & both\\
\texttt{supportcase19} & 11 & 1429 & 4287 & 1000.31 & 999.58 & 281424 & 335709 & $1.14\cdot10^{-4}$ & $2.57\cdot10^{-3}$ & neither\\
\texttt{thk\_48} & 6366 & 8609 & 27803 & 1001.75 & 995.13 & 14020 & 24871 & $3.22\cdot10^{-7}$ & $1.19\cdot10^{-5}$ & neither\\
\texttt{thk\_63} & 5694 & 7701 & 21592 & 626.02 & 552.63 & 10919 & 19800 & $9.82\cdot10^{-9}$ & $7.35\cdot10^{-9}$ & both\\
\texttt{tp-6} & 143 & 1014 & 11537 & 934.64 & 999.24 & 176033 & 193582 & $9.58\cdot10^{-9}$ & $8.95\cdot10^{-8}$ & P only\\
\texttt{tpl-tub-ws1617\_lp} & 1155 & 748 & 4721 & 851.12 & 999.33 & 95831 & 143975 & $9.59\cdot10^{-9}$ & $5.53\cdot10^{-7}$ & P only\\
\texttt{ts-palko} & 22 & 47 & 1077 & 108.36 & 149.82 & 297334 & 158400 & $9.89\cdot10^{-9}$ & $9.94\cdot10^{-9}$ & both\\
\texttt{woodlands09} & 195 & 382 & 2646 & 3.29 & 6.04 & 1108 & 2200 & $5.68\cdot10^{-9}$ & $9.00\cdot10^{-9}$ & both\\
\end{longtable}
\endgroup
\end{landscape}
\clearpage

\section*{AI acknowledgement}
Authors used ChatGPT for writing and coding assistance and take responsibility for all content.


\begin{thebibliography}{99}
\small
\setlength{\itemsep}{1pt}
\raggedright
\bibitem{sharpness} D. Applegate, O. Hinder, H. Lu, and M. Lubin. Faster first-order primal-dual methods for linear programming using restarts and sharpness. \emph{Mathematical Programming}, 201:133--184, 2023. \href{https://doi.org/10.1007/s10107-022-01901-9}{doi:10.1007/s10107-022-01901-9}.
\bibitem{pdlp21} D. Applegate, M. D\'iaz, O. Hinder, H. Lu, M. Lubin, B. O'Donoghue, and W. Schudy. Practical large-scale linear programming using primal-dual hybrid gradient. \emph{Advances in Neural Information Processing Systems}, 34, 2021. \url{https://arxiv.org/abs/2106.04756}.
\bibitem{pdlp25} D. Applegate, M. D\'iaz, O. Hinder, H. Lu, M. Lubin, B. O'Donoghue, and W. Schudy. PDLP: A practical first-order method for large-scale linear programming. \emph{Mathematical Programming Computation}, 18:1189--1233, 2026. \href{https://doi.org/10.1007/s12532-026-00309-2}{doi:10.1007/s12532-026-00309-2}.
\bibitem{pdhginfeas} D. Applegate, M. D\'iaz, H. Lu, and M. Lubin. Infeasibility detection with primal-dual hybrid gradient for large-scale linear programming. \emph{SIAM Journal on Optimization}, 34(1):459--484, 2024. \href{https://doi.org/10.1137/22M1510467}{doi:10.1137/22M1510467}.
\bibitem{bairao} J. Bai and S. Rao. A new insight on the prediction-correction framework with applications to several first-order methods. \emph{Operations Research Letters}, 68:107487, 2026. \href{https://doi.org/10.1016/j.orl.2026.107487}{doi:10.1016/j.orl.2026.107487}.
\bibitem{fejer2015} H. H. Bauschke, M. N. Dao, and W. M. Moursi. On Fej\'er monotone sequences and nonexpansive mappings. \emph{Linear and Nonlinear Analysis}, 1(2):287--295, 2015. \url{https://arxiv.org/abs/1507.05585}.
\bibitem{chambollepock2016} A. Chambolle and T. Pock. An introduction to continuous optimization for imaging. \emph{Acta Numerica}, 25:161--319, 2016. \href{https://doi.org/10.1017/S096249291600009X}{doi:10.1017/S096249291600009X}.
\bibitem{hpr} K. Chen, D. Sun, Y. Yuan, G. Zhang, and X. Zhao. HPR-LP: An implementation of an HPR method for solving linear programming. \emph{Mathematical Programming Computation}, 18:183--210, 2026. \href{https://doi.org/10.1007/s12532-025-00292-0}{doi:10.1007/s12532-025-00292-0}.
\bibitem{ergodicpr} K. Chen, D. Sun, Y. Yuan, G. Zhang, and X. Zhao. Peaceman--Rachford splitting method converges ergodically for solving convex optimization problems. arXiv:2501.07807, 2025. \url{https://arxiv.org/abs/2501.07807}.
\bibitem{hprrelationships} K. Chen, D. Sun, Y. Yuan, G. Zhang, and X. Zhao. On the relationships among GPU-accelerated first-order methods for solving linear programming. \emph{Journal of Computational Mathematics}, 45(1):30--51, 2027; published online 2026. \href{https://doi.org/10.4208/jcm.2606-m2025-0260}{doi:10.4208/jcm.2606-m2025-0260}.
\bibitem{pdfp2o} P. Chen, J. Huang, and X. Zhang. A primal--dual fixed point algorithm for convex separable minimization with applications to image restoration. \emph{Inverse Problems}, 29:025011, 2013. \href{https://doi.org/10.1088/0266-5611/29/2/025011}{doi:10.1088/0266-5611/29/2/025011}.
\bibitem{pdfp} P. Chen, J. Huang, and X. Zhang. A primal-dual fixed point algorithm for minimization of the sum of three convex separable functions. \emph{Fixed Point Theory and Applications}, 2016:54, 2016. \href{https://doi.org/10.1186/s13663-016-0543-2}{doi:10.1186/s13663-016-0543-2}.
\bibitem{combettes2018} P. L. Combettes. Monotone operator theory in convex optimization. \emph{Mathematical Programming}, 170:177--206, 2018. \href{https://doi.org/10.1007/s10107-018-1303-3}{doi:10.1007/s10107-018-1303-3}. \url{https://arxiv.org/abs/1802.02694}.
\bibitem{condatsurvey} L. Condat, D. Kitahara, A. Contreras, and A. Hirabayashi. Proximal splitting algorithms for convex optimization: A tour of recent advances, with new twists. \emph{SIAM Review}, 65(2):375--435, 2023. \href{https://doi.org/10.1137/20M1379344}{doi:10.1137/20M1379344}.
\bibitem{condat2026} L. Condat, A. Sadiev, and P. Richt\'arik. A Nesterov-accelerated primal--dual splitting algorithm for convex nonsmooth optimization. arXiv:2604.09245v2, 2026. \url{https://arxiv.org/abs/2604.09245v2}.
\bibitem{dontchev2009} A. L. Dontchev and R. T. Rockafellar. \emph{Implicit Functions and Solution Mappings: A View from Variational Analysis}. Springer Monographs in Mathematics. Springer, New York, 2009. Theorem~3D.1.
\bibitem{papc} Y. Drori, S. Sabach, and M. Teboulle. A simple algorithm for a class of nonsmooth convex--concave saddle-point problems. \emph{Operations Research Letters}, 43(2):209--214, 2015. \href{https://doi.org/10.1016/j.orl.2015.02.001}{doi:10.1016/j.orl.2015.02.001}.
\bibitem{hoffman} A. J. Hoffman. On approximate solutions of systems of linear inequalities. \emph{Journal of Research of the National Bureau of Standards}, 49(4):263--265, 1952. \href{https://doi.org/10.6028/jres.049.027}{doi:10.6028/jres.049.027}.
\bibitem{huangrv} W. Huang, Y. Tang, M. Wen, and H. Li. Relaxed variable metric primal-dual fixed-point algorithm with applications. \emph{Mathematics}, 10(22):4372, 2022. \href{https://doi.org/10.3390/math10224372}{doi:10.3390/math10224372}.
\bibitem{kovalev} D. Kovalev, A. Salim, and P. Richt\'arik. Optimal and practical algorithms for smooth and strongly convex decentralized optimization. \emph{Advances in Neural Information Processing Systems}, 33, 2020. \url{https://arxiv.org/abs/2006.11773}.
\bibitem{loris} I. Loris and C. Verhoeven. On a generalization of the iterative soft-thresholding algorithm for the case of non-separable penalty. \emph{Inverse Problems}, 27:125007, 2011. \href{https://doi.org/10.1088/0266-5611/27/12/125007}{doi:10.1088/0266-5611/27/12/125007}.
\bibitem{geometrypdhg} H. Lu and J. Yang. On the geometry and refined rate of primal--dual hybrid gradient for linear programming. \emph{Mathematical Programming}, 212:349--387, 2025. \href{https://doi.org/10.1007/s10107-024-02109-9}{doi:10.1007/s10107-024-02109-9}.
\bibitem{mittelmann} H. Mittelmann. Benchmarks for optimization software. \url{https://plato.asu.edu/bench.html}.
\bibitem{pc} T. Pock and A. Chambolle. Diagonal preconditioning for first order primal-dual algorithms in convex optimization. In \emph{Proceedings of the IEEE International Conference on Computer Vision}, pp. 1762--1769, 2011. \href{https://doi.org/10.1109/ICCV.2011.6126441}{doi:10.1109/ICCV.2011.6126441}.
\bibitem{robinson1981} S. M. Robinson. Some continuity properties of polyhedral multifunctions. \emph{Mathematical Programming Study}, 14:206--214, 1981. \href{https://doi.org/10.1007/BFb0120929}{doi:10.1007/BFb0120929}.
\bibitem{rockafellar} R. T. Rockafellar. \emph{Convex Analysis}. Princeton Mathematical Series, vol.~28. Princeton University Press, 1970.
\bibitem{ruiz} D. Ruiz. A scaling algorithm to equilibrate both rows and columns norms in matrices. Technical report RAL-TR-2001-034, 2001. \url{https://epubs.stfc.ac.uk/work/29557}.
\bibitem{sadiev2026} A. Sadiev, L. Condat, and P. Richt\'arik. A unified primal--dual recipe for accelerating three-operator splitting methods. arXiv:2605.26985v1, 2026. \url{https://arxiv.org/abs/2605.26985}.
\bibitem{salim} A. Salim, L. Condat, D. Kovalev, and P. Richt\'arik. An optimal algorithm for strongly convex minimization under affine constraints. \emph{Proceedings of AISTATS}, PMLR 151:4482--4498, 2022. \url{https://proceedings.mlr.press/v151/salim22a.html}.
\bibitem{zhupc} Y.-N. Zhu and X. Zhang. Two modified schemes for the primal dual fixed point method. \emph{CSIAM Transactions on Applied Mathematics}, 2(1):108--130, 2021. \href{https://doi.org/10.4208/csiam-am.2020-0042}{doi:10.4208/csiam-am.2020-0042}.
\bibitem{zhua2025} Y.-N. Zhu. Accelerated primal dual fixed point algorithm. arXiv:2511.00385v1, 2025. \url{https://arxiv.org/abs/2511.00385}.
\end{thebibliography}
\end{document}